\documentclass[11pt,reqno]{article}
\usepackage{amsmath}
\usepackage{amsthm}
\usepackage{amssymb}
\usepackage{amsfonts}
\usepackage{cases}
\usepackage{graphicx}
\usepackage{xcolor}
\usepackage[margin=1in]{geometry}
\usepackage[utf8]{inputenc}
\usepackage{verbatim}
\usepackage{caption,subcaption}
\usepackage[colorlinks,citecolor=blue,urlcolor=blue]{hyperref}
\usepackage{bm}
\usepackage{enumitem}

\numberwithin{equation}{section}

\newtheorem{Remark}{Remark}[section]
\newtheorem{Theorem}{Theorem}[section]
\newtheorem{Lemma}{Lemma}[section]
\newtheorem{Proposition}{Proposition}[section]
\newtheorem{Corollary}{Corollary}[section]
\newtheorem{Assumption}{Assumption}[section]

\newcommand{\be}{\begin{equation}}
\newcommand{\ee}{\end{equation}}
\newcommand{\bee}{\begin{equation*}}
\newcommand{\eee}{\end{equation*}}
\newcommand{\bi}{\begin{itemize}}
\newcommand{\ei}{\end{itemize}}
\DeclareMathOperator{\tr}{tr}
\DeclareMathOperator*{\argmax}{arg\,max}
\def \E{\mathbb{E}}

\def \N{\mathbb{N}}
\def \P{\mathbb{P}}

\def \R{\mathbb{R}}

\def \Lc{{\mathcal L}}
\def \Cc{{\mathcal C}}
\def \Fc{{\mathcal F}}
\def \Ac{{\mathcal A}}
\def \Bc{{\mathcal B}}
\def \Pc{{\mathcal P}}

\def \Hc{\mathcal{H}}
\def \Dc{\mathcal{D}}
\def \eps{\varepsilon}
\def \pit{\tilde{\pi}}
\def \Leb{\operatorname{\texttt{Leb}}}
\def \pih{\hat{\pi}}

\title{Infinite-Horizon Policy Iteration for Controlled Diffusions with Unbounded Coefficients}
\author{
	Zhenhua Wang\thanks{Zhongtai Securities Institute for Financial Studies, Shandong University. E-mail: \texttt{zhenhuaw@sdu.edu.cn}}\quad\quad Zhou Zhou\thanks{School of Mathematics and Statistics, University of Sydney. E-mail: \texttt{zhou.zhou@sydney.edu.au}}
}
\date{}
\begin{document}
\maketitle


\begin{abstract}
This paper studies the convergence of policy iteration for an infinite-horizon stochastic control problem where both the drift and diffusion coefficients are controlled. We allow the two coefficients to grow linearly and the reward function to grow polynomially of order $p>0$. With a sufficiently large discount rate, we show that the sequence of value functions generated by policy iteration converges to the optimal value function locally uniformly and, moreover, in the weighted sup norm of order $p+\eta$, for any $\eta>0$. While the solvability of the successive policy evaluation equations is assumed for the original problem, it is established for its entropy-regularized counterpart. Under additional Lipschitz conditions, we obtain an algebraic rate of convergence for comparable covariance matrices. {\color{black}In the norm of order $p+\eta$, the exponent in our estimate is proportional to $\eta$ for all sufficiently small $\eta>0$.} When the smallest eigenvalue of the covariance matrix grows quadratically {\color{black}in the state variable, uniformly in the action}, an algebraic rate is obtained in the {\color{black}weighted sup norm of order $p$}. Finally, by diminishing the degree of entropy regularization along the iteration, we recover the optimal value function of the original problem. In particular, taking the entropy parameter to be $1/k$ in the $k$th iteration preserves the aforementioned rates.
\end{abstract}



\section{Introduction}\label{sec:intro}

In stochastic control, one may start with an arbitrarily chosen policy, evaluate its performance and, based on the value function so obtained, improve upon the policy. By repeating this procedure, commonly referred to as {\it policy iteration} (PI), one hopes to recover the optimal value function. How well does the value function obtained after a given number of iterations approximate the optimal one?

Consider an infinite-horizon stochastic control problem with drift and diffusion coefficients of linear growth in $x\in\R^d$ and a reward function of polynomial growth of order $p>0$. As long as the discount rate is large enough, the expected total discounted reward is bounded in absolute value by $C(1+|x|^2)^{p/2}$, uniformly in the choice of the control. Let $V_0$ be the optimal value function and $v^k$ be the value function obtained in the $k$th iteration of PI. Given that $\|v^k\|_p\leq C$ for all $k\in\N$, where $\|f\|_p:=\sup_{x\in\R^d}|f(x)|/(1+|x|^2)^{p/2}$, it is natural to ask whether $\|V_0-v^k\|_p\to 0$ as $k\to\infty$.

For the stochastic linear-quadratic control problem in \cite{LLPX}, the answer is affirmative. Even with both the drift and diffusion controlled, $v^k$ and $V_0$ are quadratic forms, so that $\|V_0-v^k\|_2=\sup_{|x|=1}|V_0(x)-v^k(x)|\to0$ by the convergence of the associated matrices. {\color{black}For a reward function of quadratic {\it growth}, however, $v^k$ and $V_0$ need not be homogeneous of degree two. It is then unclear how to estimate the error for large $|x|$ in terms of that on a fixed ball.}

What if we replace the power $p$ in the definition of $\|\cdot\|_p$ by $p+\eta$ for some $\eta>0$? Once $v^k\to V_0$ locally uniformly, we readily obtain $\|V_0-v^k\|_{p+\eta}\to0$ for any $\eta>0$. Indeed, for any $R>0$,
$$
	\sup_{|x|\geq R}\frac{|V_0(x)-v^k(x)|}{(1+|x|^2)^{(p+\eta)/2}}
	\leq \frac{2C}{(1+R^2)^{\eta/2}},\qquad \forall k\in\N.
$$
To find out how many iterations are needed to achieve a prescribed accuracy, however, one has to know how the local convergence estimates depend on the radius $R$ of the ball.

In this paper, we take up an infinite-horizon stochastic control problem in $\R^d$ with both the drift and diffusion controlled. In addition to standard PI, we consider its entropy-regularized counterpart, where the agent randomizes the control action and incurs a penalty proportional to the relative entropy of the resulting distribution with respect to a given reference measure. Specifically, we intend to answer the following three questions.
\bi
	\item[(i)] With the coefficients and the reward function allowed to grow as above, how fast does PI converge, with or without entropy regularization?
	\item[(ii)] {\color{black}How does the rate of convergence in $\|\cdot\|_{p+\eta}$ depend on $\eta$? Under what conditions can one obtain an algebraic rate in $\|\cdot\|_p$?}
	\item[(iii)] Can one recover the optimal value function of the original problem, at the same rates, by diminishing the degree of entropy regularization along {\it one} sequence of policy improvements?
\ei

To put these questions in perspective, let us recall that for discounted Markov decision processes, PI can be studied by use of the contraction property of the dynamic programming operator, possibly in a weighted sup norm (see e.g., \cite{Howard,PB} and \cite[Chapter~2]{Bertsekas}). For a diffusion process, the policy at $x$ is improved according to the derivatives of the current value function at $x$. It is far from clear how much the value at $x$ can be improved in one iteration. An early convergence result on a bounded space-time domain can be found in \cite{Puterman}. General conditions for the convergence of PI in a Markov model are formulated in \cite{JM}. When only the drift is controlled, an exponential rate of convergence, along with the stability of PI, is established in \cite{KSS} by use of backward stochastic differential equations. For stochastic games on bounded domains, a superlinear rate in the $H^2$-norm is obtained in \cite{IRZ} for an inexact PI algorithm. See also \cite{CK,TTZ} for a viscosity approach to PI for deterministic control problems.

When the diffusion coefficient is also controlled, the policy improvement involves the Hessian of the value function. Even if the value function is smooth, a maximizing action, as a function of $x$, may be discontinuous. The linear equation to be solved in the next iteration then has merely measurable leading coefficients. In the infinite-horizon setting, \cite{JMS} establishes the convergence of a generalized PI algorithm for bounded coefficients under conditions that ensure, in particular, the local Lipschitz continuity of the successive policies. A different PI algorithm, based on successively solving auxiliary linear-quadratic control problems, is proposed in \cite{PT} to accommodate non-Markovian dynamics and volatility control. For an approach based on the stochastic maximum principle, see \cite{KSSmsa}.

With entropy regularization, the improved policy takes a Gibbs form (see \eqref{gibbs} below) and depends smoothly on the gradient and Hessian of the current value function. We shall refer to the resulting algorithm as {\it Gibbs PI}. This way of randomizing the control action has drawn considerable attention due to its close connection with continuous-time reinforcement learning \cite{WZZ}. For policy improvement in mean-variance portfolio selection and optimal dividend problems, see \cite{WZ} and \cite{BGMW}, respectively. The relation between policy improvement and $q$-learning is studied in \cite{JZ,TZ}. More recently, PI has been investigated when the drift and running reward are unknown \cite{MWZZ} and when errors are allowed in both policy evaluation and policy improvement \cite{JWYZZ}. For extensions of PI to time-inconsistent control and two-state mean-field control, see \cite{HYZ} and \cite{WWY}, respectively.

For entropy-regularized stochastic control on an infinite horizon, a major difficulty in establishing the convergence of PI is to contain the growth of the entropy term along the iteration. When the diffusion coefficient is independent of the control, this is achieved in \cite{HWZ} by deriving a logarithmic bound on the entropy term and moving back and forth between H\"older and Sobolev spaces. With the diffusion still uncontrolled, a probabilistic approach, based on representations of the value functions and their derivatives, is developed in \cite{MWZ}. Under suitable smoothness and boundedness conditions, a superexponential rate is obtained for a finite horizon and for an infinite horizon with a sufficiently large discount rate (see Theorems~2.4 and~3.2 therein). Of particular interest to us is the one-dimensional diffusion control problem in \cite[Section~4]{MWZ}. The convergence in \cite[Theorem~4.5]{MWZ} is local in $x$. To obtain a superexponential rate uniformly in $x$, it is further required in \cite[Theorem~4.7]{MWZ} that the discount rate be large enough and that the effect of the action on the drift, diffusion and reward vanish as $|x|\to\infty$.

For a multidimensional state process, two cases are investigated in \cite{TWZ}. In the first case, with bounded coefficients and rewards, a uniform $\Cc^{2,\alpha}$ bound for the value functions is obtained when the discount rate is sufficiently large and the variation of the covariance matrix with the action is sufficiently small. The quantitative estimate in \cite[Theorem~3.2]{TWZ} contains a term depending on this variation. When the diffusion is uncontrolled, this term vanishes and we recover an exponential rate (see Remark~3.1 therein). A smallness condition on the effect of the control on the diffusion is also used in \cite{YDT} to obtain a superpolynomial rate for a proximal gradient algorithm. In the second case considered in \cite{TWZ}, the drift and diffusion coefficients are allowed to grow linearly and the reward function polynomially, as in the present paper. While the well-posedness of the exploratory Hamilton--Jacobi--Bellman (HJB) equation is established in \cite[Proposition~4.1]{TWZ} with both coefficients controlled, the local $\Cc^{1,\alpha}$ convergence of PI in \cite[Theorem~5.1]{TWZ} is obtained when the diffusion coefficient is independent of the control.

{\color{black}Of particular relevance to us is the finite-horizon problem studied in \cite{DWYZ}. There,} estimates for linear parabolic equations are used to infer from the vanishing increments of the value functions that the Bellman residual tends to zero locally in measure. {\color{black}We find it particularly appealing that, although the policy improvement involves the Hessian of the current value function, this argument does not require strong convergence of the Hessians.} For a fixed entropy parameter $\lambda>0$, \cite[Theorem~2.1]{DWYZ} allows for general control dependence of the uniformly elliptic covariance matrix. With bounded coefficients and rewards, the successive policy evaluations are shown to be well-defined, the value functions converge locally uniformly, and the total variation distance between the current policy and the optimal one converges to zero locally in $L^l$ for all $1\leq l<\infty$. The case with state absorption is further studied in \cite[Theorem~2.2]{DWYZ}.

Let us now return to (i). For standard PI, we assume that the successive policy evaluation equations admit strong solutions and verify this assumption in dimension one. For Gibbs PI, the improved policies have locally H\"older continuous densities. This by itself does not ensure that the next policy evaluation is well-defined. Indeed, there is no a priori growth bound on the derivatives of $v^k$ at infinity. It is thus unclear whether the discounted entropy cost associated with the next policy is even integrable. {\color{black}As in \cite[proof of Theorem~2.1 (i)]{DWYZ} and \cite[proof of Corollary~5.1]{TWZ}, we make use of the policy improvement inequality. In our setting, $v^k$ still serves as a lower solution to the equation for $v^{k+1}$ whenever $0<\lambda_{k+1}\leq\lambda_k$. Together with an upper solution of polynomial growth independent of $k$, this allows us to establish by induction both the classical solvability of the successive equations and the desired integrability (see Theorem~\ref{thm:solv}).}

Let $V_\lambda$ be the optimal value function under entropy regularization with parameter $\lambda>0$. We show in Theorem~\ref{thm:conv} that $v^k\uparrow V_\lambda$ for Gibbs PI with a fixed $\lambda>0$ and $v^k\uparrow V_0$ for standard PI. In both cases, the convergence is locally uniform and the first and second derivatives converge locally in measure. For Gibbs PI, it turns out that the error $V_\lambda(0)-v^k(0)$ at the origin alone controls the $L^l$-norm, for any $1\leq l<\infty$, of the total variation distance between $\pi^k$ and the optimal policy on any given ball $B_R$ (see \eqref{maintv}). As in \cite{DWYZ}, no smallness condition on the control of the diffusion is needed. Our main concern, however, is how to estimate the error simultaneously for {\it all} initial states when the coefficients and the reward function are unbounded.

To obtain a rate, we further impose the Lipschitz conditions in Assumption~\ref{ass:rate} and require that the covariance matrices for different actions at the {\it same} $x$ be comparable, uniformly in $x$ (see \eqref{compA}). Note that the ratio of the largest to the smallest eigenvalue of each such matrix can still be unbounded in $x$. For a fixed $\lambda\geq 0$, with $\lambda=0$ corresponding to standard PI, we show in Theorem~\ref{thm:rates} (i) that, for some $\theta\in(0,1/2)$ independent of $\eta$, $\|V_\lambda-v^k\|_{p+\eta}\leq C_\eta k^{-\eta\theta/2}$ for all $0<\eta\leq\eta_0$, where $\eta_0>0$ is specified below \eqref{discount}. For Gibbs PI, the constants in this estimate can be chosen uniformly as the entropy parameter tends to zero.

{\color{black}As to (ii), even if $C_\eta$ were bounded in $\eta$, letting $\eta\searrow 0$ in \eqref{rateA} would give no rate in $\|\cdot\|_p$, as $k^{-\eta\theta/2}\to 1$ for each fixed $k$.} On the other hand, when the smallest eigenvalue of the covariance matrix grows quadratically in $x$, we obtain, for any fixed $\lambda\geq 0$, $\|V_\lambda-v^k\|_p\leq Ck^{-\theta/(1-\theta)}$ for a possibly different $\theta\in(0,1/2)$ (see Theorem~\ref{thm:rates} (ii)). The optimal exponents in these estimates remain open.

{\color{black}Adapting the switching argument in \cite[Proposition~4.5]{DWYZ},
we relate the error $V_\lambda(z)-v^k(z)$ to the improvement
$v^{k+1}(z)-v^k(z)$ at the same state $z$
(see Lemmas~\ref{switch} and~\ref{step}). Under \eqref{compA}, we transform an ellipsoid centered at $z$ into a fixed ball, at the expense of reducing the discount rate to $\rho/(1+|z|^2)$. If the weighted error of order $p+\eta$ attains its maximum at $z$, this maximum is bounded by $C(1+|z|^2)^{-\eta/2}$. Thus, the reduced discount rate can be small only when the weighted error is already small. Under \eqref{compB}, a different change of variables leaves the discount rate intact and allows us to take $\eta=0$. In either case, the desired rate follows from a recursive estimate for the weighted error (see Lemma~\ref{recurrence}).}

Finally, the convergence of the optimal value function as the degree of regularization diminishes has been studied in \cite{RZ,TZZ}. {\color{black}In the context of PI, the possibility of varying the entropy parameter along the iteration} is discussed in \cite[Section~3, (19)--(20)]{TZ} for a finite-horizon drift control problem. For stochastic exit time problems, a decreasing entropy parameter is employed in \cite{SSZ} along a continuous-time policy mirror descent flow. See also \cite{KSSZ} for mirror descent with measure-valued controls and \cite{FW} for simultaneous updates of the policy and the value function in continuous time.

To address (iii), take {\it any} positive sequence $\lambda_k \searrow 0$. Given $v^k$, we improve the policy with $\lambda_{k+1}$ and evaluate the resulting policy with this same $\lambda_{k+1}$. We show in Theorem~\ref{vanishing} that $v^k\uparrow V_0$ and $\|V_0-v^k\|_{p+\eta}\to0$ for all $\eta>0$, where $V_0$ denotes the optimal value function of the original problem. Moreover, the additional error in either estimate in Theorem~\ref{thm:rates} is bounded by $Ct(1+{\color{black}[(\ln(1/t))\vee0]})$ with $t=\lambda_{\lfloor k/2\rfloor+1}$. In particular, by taking $\lambda_k=1/k$, we retain both rates, even if the entropy penalty is removed in evaluating the performance of the resulting policies. This provides a way to approximate $V_0$ by solving only one linear equation in each iteration, even when it is unclear whether standard PI is well-defined.


The rest of the paper is organized as follows. In Section~\ref{model}, we introduce the model and state our main results. Sections~\ref{reg} and \ref{local} are devoted to the well-posedness and convergence of PI, respectively. We establish the rates of convergence in Section~\ref{rateproof} and study PI with vanishing entropy regularization in Section~\ref{anneal}. 

\subsection{Notation}
Let $\N$ be the set of all positive integers. For $d,m,\ell\in\N$, we take $d$ to be the dimension of the state process, $m$ that of the driving Brownian motion and $\ell$ that of the Euclidean space containing the action space. We denote by $|\cdot|$ the Euclidean norm of a vector or the Frobenius norm of a matrix. Given a matrix $Q$, let $Q^\top$ be its transpose and, if $Q$ is square, $\tr Q$ its trace. Inequalities between symmetric matrices are understood in the sense of quadratic forms. For any $x\in\R^d$ and $R>0$, denote by $B_R(x)$ the open ball centered at $x$ with radius $R$ and write $B_R:=B_R(0)$. We use the same notation for balls in $\R^\ell$ and denote by $\Leb(D)$ the Lebesgue measure of a Borel set $D$.

For any $q>0$ and $f:\R^d\to\R$, let
$$
	w_q(x):=(1+|x|^2)^{q/2},\qquad
	\|f\|_q:=\sup_{x\in\R^d}\frac{|f(x)|}{w_q(x)}
	=\sup_{x\in\R^d}\frac{|f(x)|}{(1+|x|^2)^{q/2}}.
$$
In particular, we take $q=p$ or $q=p+\eta$ for some $\eta>0$, where $p$ is the order of growth of the reward function in Assumption~\ref{ass:data} (ii) below. For instance, $\|f\|_2=\sup_{x\in\R^d}|f(x)|/(1+|x|^2)$. We always write $\|f\|_{L^l(D)}$ for the usual Lebesgue norm on $D$, $1\leq l\leq\infty$.

Given an open set $D\subset\R^d$ and $1\leq l<\infty$, let $W^{2,l}(D)$ be the space of functions whose weak derivatives up to order two, including the functions themselves, belong to $L^l(D)$. We say that $v\in W^{2,l}_{\rm loc}(D)$ if $v\in W^{2,l}(D')$ for any open $D'$ with $\overline{D'}$ compact and contained in $D$. We denote by $D_xv$ and $D_x^2v$ the gradient and Hessian of $v$, respectively, understood in the weak sense whenever appropriate. By $v$ being locally $\Cc^{2,\alpha}$ on $\R^d$, we mean that for each $R>0$, $v\in\Cc^{2,\alpha_R}(\overline B_R)$ for some $\alpha_R\in(0,1)$. Throughout the paper, $C$ denotes a generic positive constant, independent of the number of iterations, which may vary from line to line. {\color{black}When we wish to emphasize the dependence of $C$ on certain quantities, we indicate them by subscripts. For instance, $C_{\gamma,l}$, $C_D$ and $C_{x,T}$ may depend on $(\gamma,l)$, $D$ and $(x,T)$, respectively, in addition to the fixed data of the problem.} We write $f\asymp g$ if $cg\leq f\leq Cg$ for some $c,C>0$.


\section{Model Setup and Main Results}\label{model}

\subsection{The Original Problem}

Let $U\subset\R^\ell$ be a nonempty compact set and take $\rho>0$. Given $b:\R^d\times U\to\R^d$, $\sigma:\R^d\times U\to\R^{d\times m}$ and $r:\R^d\times U\to\R$, an agent considers the controlled diffusion
\be\label{eq:sde}
	dX_t=b(X_t,\alpha_t)dt+\sigma(X_t,\alpha_t)dW_t,\quad t\geq 0,\qquad X_0=x,
\ee
where $W$ is an $m$-dimensional Brownian motion and $\alpha=(\alpha_t)_{t\geq 0}$ is a progressively measurable $U$-valued process. We adopt a weak formulation. That is, the choice of an {\it admissible standard control} includes a filtered probability space $(\Omega,\Fc,\{\Fc_t\}_{t\geq 0},\P)$ satisfying the usual conditions, $W$ and $\alpha$ as above, and a continuous adapted process $X$ satisfying \eqref{eq:sde}. The agent aims at achieving the optimal value
\be\label{eq:value}
	V_0(x):=\sup_\alpha\E_x\bigg[\int_0^\infty e^{-\rho t}r(X_t,\alpha_t)dt\bigg],\qquad x\in\R^d,
\ee
where the supremum is taken over all admissible standard controls. A Borel measurable function $\alpha:\R^d\to U$ is called a {\it standard feedback control} and is identified with the process $\alpha_t=\alpha(X_t)$ whenever \eqref{eq:sde} admits a weak solution under this choice of $\alpha$.

For any $(x,a)\in\R^d\times U$, let $\Sigma(x,a):=\sigma(x,a)\sigma(x,a)^\top$ be the covariance matrix. We denote the infinitesimal generator associated with $a\in U$ by
$$
	\Lc^a v(x):=b(x,a)\cdot D_xv(x)+\frac12\tr\big(\Sigma(x,a)D_x^2v(x)\big),\qquad x\in\R^d.
$$
To ensure, in particular, that the expected total discounted reward in \eqref{eq:value} is finite, we impose the following assumption on $b$, $\sigma$, $r$ and $\rho$.

\begin{Assumption}\label{ass:data}
	Suppose that the following hold.
	\bi[beginpenalty=10000]
		\item[(i)] $b$, $\sigma$ and $r$ are continuous on $\R^d\times U$. The maps $x\mapsto b(x,a)$, $x\mapsto\sigma(x,a)$ and $x\mapsto r(x,a)$ are locally Lipschitz, uniformly in $a\in U$, i.e., for any $R>0$,
		$$
			\sup_{\substack{x,y\in B_R, x\neq y, a\in U}}
			\frac{|b(x,a)-b(y,a)|+|\sigma(x,a)-\sigma(y,a)|+|r(x,a)-r(y,a)|}{|x-y|}<\infty.
		$$
		\item[(ii)] There exist $p>0$ and finite constants $B,S,F>0$ such that, for all $(x,a)\in\R^d\times U$,
		\be\label{growth}
			\begin{aligned}
				|b(x,a)|&\leq B(1+|x|^2)^{1/2},\quad
				|\sigma(x,a)|\leq S(1+|x|^2)^{1/2},\quad
				|r(x,a)|&\leq F(1+|x|^2)^{p/2}.
			\end{aligned}
		\ee
		\item[(iii)] $\sigma$ is uniformly nondegenerate, i.e., there exists $\eta_0>0$ such that
		$$
			\xi^\top\Sigma(x,a)\xi\geq\eta_0|\xi|^2,\quad
			\forall \xi\in\R^d,\ (x,a)\in\R^d\times U .
		$$
		\item[(iv)] The discount rate $\rho$ satisfies
		\be\label{discount}
			\rho>\rho_p:=pB+\frac{p}{2}\max\{1,p-1\}S^2.
		\ee
	\ei
\end{Assumption}

For instance, when $p=2$, \eqref{discount} amounts to $\rho>2B+S^2$. For any $q>0$, let $\rho_q:=qB+\frac{q}{2}\max\{1,q-1\}S^2$. As $q\mapsto\rho_q$ is continuous and increasing, \eqref{discount} allows us to take the constant $\eta_0$ in Assumption~\ref{ass:data} (iii) smaller, if necessary, so that $0<\eta_0\leq 1$ and $\rho>\rho_{p+\eta_0}$. We fix such an $\eta_0$ throughout the paper. In particular, the same discount rate will allow us to apply Lemma~\ref{lyap} below to both $w_p$ and $w_{p+\eta}$ for any $\eta\in(0,\eta_0]$.

\subsection{The Entropy-Regularized Problem}

Denote by $\Pc(U)$ the set of all probability measures on $U$, endowed with the topology of weak convergence. Fix a reference measure $\nu\in\Pc(U)$. For any $\varpi\in\Pc(U)$, the Kullback--Leibler divergence of $\varpi$ from $\nu$ is given by $D_{KL}(\varpi\|\nu):=\int_U\ln(\frac{d\varpi}{d\nu})d\varpi$ if $\varpi\ll\nu$, and $D_{KL}(\varpi\|\nu):=\infty$ otherwise. Note that $\varpi\mapsto D_{KL}(\varpi\|\nu)$ is Borel measurable, thanks to the variational representation
$$
	D_{KL}(\varpi\|\nu)=\sup_{f\in\Cc(U)}\bigg\{\int_U f(a)\varpi(da)-\ln\int_U e^{f(a)}\nu(da)\bigg\}.
$$
For any $\varpi\in\Pc(U)$ and $x\in\R^d$, we write
$$
	g^\varpi(x):=\int_U g(x,a)\varpi(da)\quad \text{for }g=b,\Sigma,r,\qquad
	\Lc^\varpi v(x):=\int_U\Lc^a v(x)\varpi(da).
$$
A {\it relaxed control} is a progressively measurable $\Pc(U)$-valued process $\pi=(\pi_t)_{t\geq 0}$. As in \eqref{eq:sde}, we work with a weak formulation. We say that $\pi$ is admissible if, with a $d$-dimensional Brownian motion $W$ and a continuous adapted process $X$,
\be\label{eq:relaxed}
	dX_t=b^{\pi_t}(X_t)dt+\sigma^{\pi_t}(X_t)dW_t,\quad X_0=x,\qquad
	\E_x\bigg[\int_0^\infty e^{-\rho t} D_{KL}(\pi_t\|\nu)dt\bigg]<\infty,
\ee
where $\sigma^\varpi(x):=(\Sigma^\varpi(x))^{1/2}$ denotes the positive symmetric square root. Given $\lambda>0$, the optimal value function under entropy regularization is given by
\be\label{eq:relvalue}
	V_\lambda(x):=\sup_{\pi}\E_x\bigg[\int_0^\infty e^{-\rho t}\big(r^{\pi_t}(X_t)-\lambda D_{KL}(\pi_t\|\nu)\big)dt\bigg],\qquad x\in\R^d,
\ee
with the supremum taken over all admissible relaxed controls. We always use $V_0$ for the optimal value function in \eqref{eq:value}.

For a Borel measurable $\pi:\R^d\to\Pc(U)$, the relaxed control given by $\pi_t=\pi(X_t)$ is called a {\it relaxed feedback control}. We write $g^\pi(x):=g^{\pi(x)}(x)$ for $g=b,\Sigma,\sigma,r$, and similarly for $\Lc^\pi$. In particular, $(\sigma^\pi(x))^2=\int_U\Sigma(x,a)\pi(x,da)$. For a standard feedback control $\alpha:\R^d\to U$, we write $g^\alpha(x):=g(x,\alpha(x))$ for $g=b,\Sigma,\sigma,r$ and $\Lc^\alpha v(x):=\Lc^{\alpha(x)}v(x)$. Note that if $\pi(x)=\delta_{\alpha(x)}$, then $\Lc^\pi=\Lc^\alpha$ and $r^\pi=r^\alpha$.

\subsection{Policy Iteration}

Given $v$ twice differentiable at $x\in\R^d$, write $H[v](x,a):=\Lc^av(x)+r(x,a)$ for all $a\in U$. The Hamiltonians associated with \eqref{eq:value} and \eqref{eq:relvalue} are given, respectively, by
\be\label{eq:score}
	\Hc_0[v](x):=\max_{a\in U}H[v](x,a),\qquad
	\Hc_\lambda[v](x):=\lambda\ln\int_U\exp\bigg(\frac{H[v](x,a)}{\lambda}\bigg)\nu(da),\quad \lambda>0.
\ee
As we will see in \eqref{gibbsid} below, the maximizer in the entropy-regularized problem takes the Gibbs form
\be\label{gibbs}
	\Gamma_\lambda[v](x,da):=\frac{\exp\big(\frac{1}{\lambda}H[v](x,a)\big)\nu(da)}
	{\int_U\exp\big(\frac{1}{\lambda}H[v](x,a')\big)\nu(da')},\qquad x\in\R^d.
\ee
For $v\in W^{2,d}_{\text{loc}}(\R^d)$, we take Borel measurable versions of $D_xv$ and $D_x^2v$, setting them equal to zero on the exceptional null set. Note that a maximizer of $H[v](x,\cdot)$ can always be chosen measurably in $x$ by the measurable maximum theorem (\cite[Theorem~18.19]{AB06}).

We are now ready to introduce the {\it policy iteration algorithm} (PI). Throughout the paper, we are interested in the following three cases.
\bi[beginpenalty=10000]
	\item[(a)] {\it Gibbs PI with a fixed entropy parameter.} Fix $\lambda>0$ and let $\lambda_k=\lambda$ for all $k\in\N$. We take $\pi^1(x)=\nu$ for all $x\in\R^d$ and aim at finding $V_\lambda$ in \eqref{eq:relvalue}.
	\item[(b)] {\it Gibbs PI with vanishing entropy regularization.} Take $\pi^1(x)=\nu$ for all $x\in\R^d$ and a sequence $\{\lambda_k\}_{k\in\N}$ in $(0,\infty)$ with {\color{black}$\lambda_k \searrow 0$}. In this case, we aim at finding $V_0$ in \eqref{eq:value}.
	\item[(c)] {\it Standard PI.} Let $\lambda_k=0$ for all $k\in\N$ and take any Borel measurable $\alpha^1:\R^d\to U$. As in (b), we aim at finding $V_0$.
\ei
Given $\pi^k$ in (a) and (b), or $\alpha^k$ in (c), $k\in\N$, we proceed as follows.
\bi
	\item[(i)] {\it Policy evaluation.} Find $v^k$ with $\|v^k\|_p<\infty$ satisfying
	\be\label{eval}
		\rho v^k(x)=
		\begin{cases}
			\Lc^{\pi^k}v^k(x)+r^{\pi^k}(x)-\lambda_k D_{KL}(\pi^k(x)\|\nu),&\hbox{in (a) and (b)},\\
			\Lc^{\alpha^k}v^k(x)+r^{\alpha^k}(x),&\hbox{in (c)}.
		\end{cases}
	\ee
	\item[(ii)] {\it Policy improvement.} With $v^k$ obtained in (i), take a Borel measurable $\pi^{k+1}$ or $\alpha^{k+1}$, respectively, such that
	\be\label{greedy}
		\begin{cases}
			\pi^{k+1}(x,da)=\Gamma_{\lambda_{k+1}}[v^k](x,da),&\hbox{in (a) and (b)},\\
			\displaystyle\alpha^{k+1}(x)\in\argmax_{a\in U}H[v^k](x,a),&\hbox{in (c)}.
		\end{cases}
	\ee
\ei
Note that in (b), while $\pi^k$ is evaluated with $\lambda_k$, it is $\lambda_{k+1}$ that enters \eqref{greedy}, as $\pi^{k+1}$ will be evaluated with $\lambda_{k+1}$ in the next iteration. In (c), both \eqref{eval} and \eqref{greedy} are understood to hold a.e.\ in $\R^d$.

For standard PI, even when $v^k$ is smooth, a maximizer of $H[v^k](x,\cdot)$ may be discontinuous in $x$. In view of this, we impose the following assumption.

\begin{Assumption}\label{ass:evaluation}
	For standard PI, suppose that, for each $k\in\N$, \eqref{eval} with the policy $\alpha^k$ obtained in the iteration admits a solution $v^k\in\Cc(\R^d)\cap W^{2,d}_{\rm loc}(\R^d)$ with $\|v^k\|_p<\infty$.
\end{Assumption}

\begin{Remark}
When $d=1$, Assumption~2.2 holds for any initial policy
and any choice of Borel measurable maximizers in \eqref{greedy};
see Lemma~\ref{ordinaryexists} below.
\end{Remark}

For Gibbs PI, the solvability of \eqref{eval} will be established under Assumption~\ref{ass:data} alone. To control the growth of the entropy term along the iteration, we will further impose the following.

\begin{Assumption}\label{ass:entropy}
	Suppose that one of the following holds.
	\bi[beginpenalty=10000]
		\item[(i)] $U$ is finite and $\min_{a\in U}\nu(\{a\})>0$.
		\item[(ii)] The maps $a\mapsto b(x,a)$, $a\mapsto\sigma(x,a)$ and $a\mapsto r(x,a)$ are Lipschitz, uniformly in $x$ on compact sets, i.e., for any $R>0$,
		$$
			\sup_{\substack{x\in B_R\\ a,a'\in U,\ a\neq a'}}
			\frac{|b(x,a)-b(x,a')|+|\sigma(x,a)-\sigma(x,a')|+|r(x,a)-r(x,a')|}{|a-a'|}<\infty.
		$$
		And there exist constants $\gamma,\beta>0$ and $\iota\in(0,1)$ such that
		\be\label{mass}
			\nu(U\cap B_r(a))\geq\iota r^\beta,\qquad\forall a\in U, 0<r<\gamma.
		\ee
	\ei
\end{Assumption}

\begin{Remark}
	Suppose that $\Leb(U)>0$ and $\nu$ is the uniform distribution on $U$. In this case, \eqref{mass} with $\beta=\ell$ amounts to the volume condition in \cite[Assumption~3.1 (v)]{WWY}, i.e., for some $\gamma>0$ and $\iota\in(0,1)$,
	$$
		\Leb(U\cap B_r(a))\geq\iota\Leb(B_r(a))=\iota\Leb(B_1(0))r^\ell,\qquad
		\forall a\in U,\quad 0<r<\gamma.
	$$
	As pointed out in \cite[Remark~3.2]{WWY}, this follows from the uniform cone condition in \cite[Assumption~3]{BHWZ} and \cite[Assumption~4.10]{HWZ}. Indeed, the intersection of $B_r(a)$ with a cone of fixed opening and vertex $a$ occupies a fixed proportion of $B_r(a)$. For $\ell=1$, it suffices that either $[a,a+r]$ or $[a-r,a]$ be contained in $U$ for all $r$ small enough, uniformly in $a\in U$. Note that \eqref{mass} does not require $\nu$ to have a density with respect to the Lebesgue measure on $\R^\ell$.
\end{Remark}

\subsection{Main Results}

Our first result concerns the well-posedness of the Hamilton--Jacobi--Bellman (HJB) equation and that of PI in \eqref{eval}--\eqref{greedy}. For ease of presentation, let $M:=F/(\rho-\rho_p)$, with $F$ and $\rho_p$ as in \eqref{growth} and \eqref{discount}, respectively.

\begin{Theorem}\label{thm:solv}
	Suppose that Assumption~\ref{ass:data} holds.
	\bi
		\item[(i)] For any $\lambda\geq 0$, $V_\lambda$ is the unique classical solution to the HJB equation
		\be\label{hjb}
			\rho v(x)=\Hc_\lambda[v](x),\quad x\in\R^d,\qquad \|v\|_p<\infty.
		\ee
		Moreover, for any $R>0$, there exists $\alpha_R\in(0,1)$ such that $\sup_{\lambda\geq 0}\|V_\lambda\|_{\Cc^{2,\alpha_R}(\overline B_R)}<\infty$.
		\item[(ii)] For any nonincreasing sequence $\{\lambda_k\}_{k\in\N}$ in $(0,\infty)$, Gibbs PI is well-defined. More precisely, for each $k\in\N$, \eqref{eval} admits a unique classical solution $v^k$ with $\|v^k\|_p<\infty$. Furthermore, $v^k$ is locally $\Cc^{2,\alpha}$, \eqref{eq:relaxed} admits an admissible weak realization under $\pi^k$, and $v^k$ coincides with the value function associated with $\pi^k$ and $\lambda_k$.
		\item[(iii)] For any Borel measurable $\alpha:\R^d\to U$, \eqref{eq:sde} admits a weak solution with $\alpha_t=\alpha(X_t)$. Whenever \eqref{eval} with $\alpha^k=\alpha$ and $\lambda_k=0$ admits a solution as in Assumption~\ref{ass:evaluation}, the solution is unique and coincides with the value function under any such weak realization.
	\ei
	In all the above, $\|V_\lambda\|_p\leq M$ and $\|v^k\|_p\leq M$ for all $\lambda\geq 0$ and $k\in\N$ for which the evaluations are defined.
\end{Theorem}

We now turn to the convergence of PI. In the next two theorems, we fix $\lambda\geq 0$ and take $\lambda_k=\lambda$ for all $k\in\N$. For $\lambda>0$, we consider Gibbs PI in (a) and denote by $\pi_\lambda^*:=\Gamma_\lambda[V_\lambda]$ the optimal relaxed feedback control. For $\lambda=0$, we consider standard PI in (c), with $V_0$ given by \eqref{eq:value}. For $\varpi,\varpi'\in\Pc(U)$, let $\|\varpi-\varpi'\|_{\rm TV}:=\sup_{D\in\Bc(U)}|\varpi(D)-\varpi'(D)|$, where $\Bc(U)$ denotes the Borel $\sigma$-algebra of $U$.

\begin{Theorem}\label{thm:conv}
	Let Assumption~\ref{ass:data} hold. Suppose, in addition, that Assumption~\ref{ass:entropy} holds if $\lambda>0$ and Assumption~\ref{ass:evaluation} holds if $\lambda=0$. Then
	\be\label{mainconv}
		v^1\leq v^2\leq \cdots\leq V_\lambda,\qquad
		\lim_{k\to\infty}\|V_\lambda-v^k\|_{p+\eta}=0,\qquad \eta>0 .
	\ee
	In particular, $v^k\to V_\lambda$ locally uniformly on $\R^d$. Moreover, for any $R>0$, there exist $\gamma_R\in(0,1)$ and $C_R>0$ such that, for all $k\in\N$,
	\be\label{mainjets}
		\int_{B_R}\big(|D_x(V_\lambda-v^k)|+|D_x^2(V_\lambda-v^k)|\big)^{\gamma_R}\,dx
		\leq C_R\big(V_\lambda(0)-v^k(0)\big)^{\gamma_R}.
	\ee
	Hence, $D_xv^k$ and $D_x^2v^k$ converge in measure on $B_R$ to $D_xV_\lambda$ and $D_x^2V_\lambda$, respectively.
	\bi
		\item[(i)] For standard PI, if $H[V_0](x,\cdot)$ admits a unique maximizer for a.e.\ $x\in\R^d$, then $\{\alpha^k\}_{k\in\N}$ converges to this maximizer in measure on $B_R$.
		\item[(ii)] For Gibbs PI, given any $l\in[1,\infty)$, there exists $C_{R,l,\lambda}>0$ such that
		\be\label{maintv}
			\int_{B_R}\|\pi^k(x)-\pi_\lambda^*(x)\|_{\rm TV}^l\,dx
			\leq C_{R,l,\lambda}\big(V_\lambda(0)-v^k(0)\big)^{\min\{\gamma_R,l/2\}} .
		\ee
	\ei
\end{Theorem}

Note that Theorem~\ref{thm:conv} allows the covariance matrix to depend on the control in a general manner subject to Assumption~\ref{ass:data}. In particular, the ratio of its largest to its smallest eigenvalue need not be bounded on $\R^d$. To derive a rate of convergence, we further impose the following.

\begin{Assumption}\label{ass:rate}
	Suppose that there exists $L>0$ such that the following hold.
	\bi[beginpenalty=10000]
		\item[(i)] The maps $x\mapsto b(x,a)$ and $x\mapsto\sigma(x,a)$ are Lipschitz, uniformly in $a\in U$, with
		$$
			\sup_{\substack{x,y\in\R^d, x\neq y, a\in U}}
			\frac{|b(x,a)-b(y,a)|+|\sigma(x,a)-\sigma(y,a)|}{|x-y|}\leq L.
		$$
		\item[(ii)] For each $a\in U$, $|D_xr(x,a)|\leq L(1+|x|^2)^{(p-1)/2}$ for a.e.\ $x\in\R^d$, where $p$ is as in Assumption~\ref{ass:data} (ii).
		\item[(iii)] For Gibbs PI under Assumption~\ref{ass:entropy} (ii), we further require that, for all $x\in\R^d$ and $a,a'\in U$,
		\be\label{actionLip}
			\begin{cases}
				|b(x,a)-b(x,a')|+|\sigma(x,a)-\sigma(x,a')|
				\leq L(1+|x|^2)^{1/2}|a-a'|,\\
				|r(x,a)-r(x,a')|\leq L(1+|x|^2)^{p/2}|a-a'|.
			\end{cases}
		\ee
	\ei
\end{Assumption}

\begin{Theorem}\label{thm:rates}
	In the setting of Theorem~\ref{thm:conv}, suppose that Assumption~\ref{ass:rate} holds in addition.
	\bi[beginpenalty=10000]
		\item[(i)] Suppose there exists $C_*\geq 1$ such that
		\be\label{compA}
			\Sigma(x,a)\leq C_* \Sigma(x,a'),\qquad x\in\R^d,\quad a,a'\in U .
		\ee
		Then there exists $\theta\in(0,1/2)$ such that, for any $\eta\in(0,\eta_0]$, we can find $C_\eta>0$ satisfying
		\be\label{rateA}
			\sup_{x\in\R^d}\frac{|V_\lambda(x)-v^k(x)|}{(1+|x|^2)^{(p+\eta)/2}}\leq C_\eta k^{-\eta\theta/2},\qquad\forall k\in\N.
		\ee
		\item[(ii)] Suppose there exists $c_*>0$ such that
		\be\label{compB}
			\Sigma(x,a)\geq c_*(1+|x|^2)I_d,\qquad x\in\R^d,\quad a\in U .
		\ee
		Then there exist $\theta\in(0,1/2)$ and $C>0$ such that
		\be\label{rateB}
			\sup_{x\in\R^d}\frac{|V_\lambda(x)-v^k(x)|}{(1+|x|^2)^{p/2}}\leq C k^{-\theta/(1-\theta)},\qquad\forall k\in\N.
		\ee
	\ei
	The constant $\theta$ in (i) is independent of $\eta$ and may differ from that in (ii). For Gibbs PI, given any $\bar\lambda>0$, the constants in \eqref{rateA} and \eqref{rateB} can be chosen independently of $\lambda\in(0,\bar\lambda]$.
\end{Theorem}

\begin{Remark}
	Note that \eqref{compA} compares the covariance matrices for different actions at the {\it same} $x$. Neither the size of $C_*$ nor the dependence of the eigendirections on $x$ is restricted. For instance, take $\Sigma(x,a)=\operatorname{diag}(c_1(a)(1+x_1^2),c_2(a))$ in dimension two, with $c_1,c_2$ strictly positive and continuous on $U$. Then \eqref{compA} holds, although the ratio of the largest to the smallest eigenvalue is unbounded. In view of \eqref{growth}, \eqref{compB} implies \eqref{compA}. Also, for $\eta>\eta_0$, we readily get $\|V_\lambda-v^k\|_{p+\eta}\leq C_{\eta_0}k^{-\eta_0\theta/2}$ from \eqref{rateA}. We do not claim the optimality of the exponents in \eqref{rateA} and \eqref{rateB}.
\end{Remark}

We next turn to Gibbs PI in (b). Can we recover $V_0$ in \eqref{eq:value} by letting $\lambda_k \searrow 0$ in \eqref{eval}--\eqref{greedy}? Given $\pi^k$ obtained from Gibbs PI, we are also interested in its performance in the absence of the entropy penalty, i.e., $V^{\pi^k}_0(x):=\E_x[\int_0^\infty e^{-\rho t}r^{\pi^k}(X_t)dt]$, where $X$ is as in \eqref{eq:relaxed} with $\pi_t=\pi^k(X_t)$. In what follows, let $\omega(t):=t(1+{\color{black}[(\ln(1/t))\vee0]})$ for $t>0$ and $\omega(0):=0$, where ${\color{black}(\ln t)\vee0}:=\max\{\ln t,0\}$.

\begin{Theorem}[Vanishing entropy regularization]\label{vanishing}
	Let Assumptions~\ref{ass:data} and \ref{ass:entropy} hold. Take any sequence $\{\lambda_k\}_{k\in\N}$ in $(0,\infty)$ with $\lambda_k \searrow 0$ and consider $\{(v^k,\pi^k)\}_{k\in\N}$ given by Gibbs PI.
	\bi
		\item[(i)] For any $x\in\R^d$ and $\eta>0$, we have
		\be\label{annealconv}
			v^k\leq v^{k+1},\qquad v^k(x)\leq V^{\pi^k}_0(x)\leq V_0(x),\qquad
			\lim_{k\to\infty}\|V_0-v^k\|_{p+\eta}=0.
		\ee
		Moreover, \eqref{mainjets} holds with $V_0$ in place of $V_\lambda$. If $H[V_0](x,\cdot)$ admits a unique maximizer for a.e.\ $x\in\R^d$, then $\pi^k(x)$ converges weakly to the Dirac measure at this maximizer, locally in measure in $x$.\footnote{More precisely, let $d_w$ be any metric on
$\mathcal P(U)$ inducing the topology of weak convergence,
and let $\alpha^*(x)$ denote the a.e.\ unique maximizer of
$H[V_0](x,\cdot)$. Then, for any $R>0$ and $\varepsilon>0$,
\[
\lim_{k\to\infty}
\operatorname{Leb}\big\{x\in B_R:
d_w(\pi^k(x),\delta_{\alpha^*(x)})>\varepsilon\big\}=0.
\]
}
		\item[(ii)] Let Assumption~\ref{ass:rate} hold in addition. Under \eqref{compA}, take any $\eta\in(0,\eta_0]$ and let $\theta$ be as in Theorem~\ref{thm:rates} (i). Under \eqref{compB}, let $\theta$ be as in Theorem~\ref{thm:rates} (ii). Then, for all $k\geq 2$,
		\be\label{annealrate}
			\begin{aligned}
				&\|V_0-v^k\|_{p+\eta}
				\leq C_\eta\big(k^{-\eta\theta/2}+\omega(\lambda_{\lfloor k/2\rfloor+1})\big)
				&&\hbox{under \eqref{compA}},\\
				&\|V_0-v^k\|_p
				\leq C\big(k^{-\theta/(1-\theta)}+\omega(\lambda_{\lfloor k/2\rfloor+1})\big)
				&&\hbox{under \eqref{compB}},
			\end{aligned}
		\ee
		where $C_\eta$ and $C$ may depend on $\lambda_1$. The same estimates hold with $V^{\pi^k}_0$ in place of $v^k$. For $U$ finite, one can replace $\omega(t)$ in \eqref{annealrate} by $t$. In particular, for $\lambda_k=1/k$, both $V_0-v^k$ and $V_0-V^{\pi^k}_0$ satisfy the estimates in \eqref{rateA} and \eqref{rateB} under the respective assumptions.
	\ei
\end{Theorem}

\begin{Remark}
Theorem~\ref{vanishing} provides a way to approximate $V_0$ without
imposing Assumption~2.2. Indeed, since $\lambda_k>0$ for
every $k\in\mathbb N$, the well-posedness of each policy
evaluation equation is guaranteed by Theorem~\ref{thm:solv}(ii).

The weak convergence in Theorem~\ref{vanishing}(i) cannot, in general,
be strengthened to convergence in total variation.
Indeed, if $\pi^k(x)$ is nonatomic, then
$\|\pi^k(x)-\delta_a\|_{\mathrm{TV}}=1$ for any $a\in U$.
\end{Remark}


\section{Proof of Theorem \ref{thm:solv}}\label{reg}

In this section, we establish Theorem~\ref{thm:solv}. Throughout the section, we assume that Assumption~\ref{ass:data} holds.

\subsection{Some Preliminary Estimates}

\begin{Lemma}\label{lyap}
	Let $q\in[p,p+\eta_0]$ be arbitrary. For any $x\in\R^d$ and $\varpi\in\Pc(U)$ (in particular, $\varpi=\delta_a$ for $a\in U$), we have
	\be\label{weight}
		(\rho-\Lc^\varpi)w_q\geq (\rho-\rho_q)w_q
		\geq (\rho-\rho_{p+\eta_0})w_q>0 .
	\ee
	{\color{black}Moreover, for any weak solution of the state equation in \eqref{eq:sde} or \eqref{eq:relaxed}, the following estimates hold for all $T\geq 0$, even if the entropy cost in \eqref{eq:relaxed} is infinite.}
	\begin{align}
		&\E_x[e^{-\rho T}w_q(X_T)]\leq e^{-(\rho-\rho_q)T}w_q(x),
		\label{terminal}\\
		&\E_x\left[\int_T^\infty e^{-\rho t}w_q(X_t)\,dt\right]\leq \frac{e^{-(\rho-\rho_q)T}}{\rho-\rho_q}w_q(x).
		\label{tail}
	\end{align}
	Let $\alpha$ be a standard feedback control. For any $h\in\Cc(\R^d)\cap W^{2,d}_{\rm loc}(\R^d)$ with $\|h\|_p<\infty$, we have
	\be\label{comparison}
		(\rho-\Lc^\alpha)h(x)\leq 0\ \hbox{for a.e.}\ x\in\R^d\quad\Longrightarrow\quad h(x)\leq 0\ \hbox{for all}\ x\in\R^d.
	\ee
	The same holds with $\Lc^\pi$ in place of $\Lc^\alpha$ for any relaxed feedback control $\pi$.
\end{Lemma}

\begin{proof}
	For any $(x,a)\in\R^d\times U$, by \eqref{growth} we have
	$$
		\frac{\Lc^a w_q(x)}{w_q(x)}
		=\frac{q x\cdot b(x,a)}{1+|x|^2}+\frac{q|\sigma(x,a)|^2}{2(1+|x|^2)}
		+\frac{q(q-2)|\sigma(x,a)^\top x|^2}{2(1+|x|^2)^2}\leq \rho_q,
	$$
	where we used the fact that the last term is nonpositive for $q<2$, whereas $|\sigma(x,a)^\top x|^2\leq |\sigma(x,a)|^2|x|^2$ for $q\geq 2$. Then integrating the above with respect to $\varpi$ yields \eqref{weight}. By It\^o's formula, $\{e^{-\rho_q t}w_q(X_t)\}_{t\geq 0}$ is a nonnegative local supermartingale and hence a supermartingale. This gives \eqref{terminal}, from which \eqref{tail} follows by integration.

{\color{black}%
	For $R>|x|$ and $T>0$, let $\tau_R:=\inf\{t\geq 0:|X_t|>R\}$ and $\tau:=T\wedge\tau_R$. As $|X_{\tau_R}|=R$ on $\{\tau_R\leq T\}$ and $\rho>\rho_{p+\eta_0}$, by \eqref{terminal} and optional sampling with $q=p+\eta_0$,
	\be\label{stoppedweight}
		\begin{aligned}
			\E_x[e^{-\rho\tau}w_p(X_\tau)]
			&\leq \E_x[e^{-\rho T}w_p(X_T)]+
			\frac{\E_x[e^{-\rho\tau}w_{p+\eta_0}(X_\tau)]}{(1+R^2)^{\eta_0/2}}\\
			&\leq e^{-(\rho-\rho_p)T}w_p(x)+\frac{w_{p+\eta_0}(x)}{(1+R^2)^{\eta_0/2}}.
		\end{aligned}
	\ee
	In particular, for any Borel measurable $h$ with $\|h\|_p<\infty$, $\E_x[e^{-\rho\tau}|h(X_\tau)|]\to0$ as $R,T\to\infty$.
}%

	It remains to show \eqref{comparison}. As $\Lc^\alpha=\Lc^\pi$ for $\pi(x)=\delta_{\alpha(x)}$, it suffices to consider a relaxed feedback control $\pi$. Fix $\eps>0$. In view of \eqref{weight}, $(\rho-\Lc^\pi)(h-\eps w_{p+\eta_0})\leq 0$ a.e. As $\|h\|_p<\infty$, $h-\eps w_{p+\eta_0}\leq 0$ outside $B_R$ for $R$ large enough. Applying the Aleksandrov--Bakelman--Pucci (ABP) estimate on $B_R$ (see Lemma~\ref{linear} below), we get $h\leq \eps w_{p+\eta_0}$ on $\R^d$. The desired result follows by sending $\eps \searrow 0$.
\end{proof}

By \eqref{tail} with $T=0$ and $q=p$, the expected discounted reward, before deducting the entropy cost, is bounded in absolute value by $Mw_p(x)$. As the constant relaxed feedback control $\pi(x)=\nu$ incurs no entropy cost, we have $|V_\lambda(x)|\leq Mw_p(x)$ for all $\lambda\geq 0$ and $x\in\R^d$.


\subsection{The HJB Equation}

Given $f\in\Cc(U)$ and $t>0$, consider the Gibbs measure
{\color{black}%
\be\label{eq:gibbsmeasure}
	\mathcal{G}_t(f)(da):=\frac{e^{f(a)/t}\nu(da)}{\int_U e^{f(a')/t}\nu(da')}.
\ee
}%
{\color{black}By \eqref{eq:gibbsmeasure}, the density of $\mathcal{G}_t(f)$ with respect to $\nu$ is bounded from above and away from zero. Hence,} for any $\varpi\in\Pc(U)$ with $D_{KL}(\varpi\|\nu)<\infty$, a direct calculation yields
\be\label{gibbsid}
	t\ln\int_U e^{f/t}\,d\nu-\int_U f\,d\varpi+
	t D_{KL}(\varpi\|\nu)=t D_{KL}(\varpi\|\mathcal{G}_t(f)).
\ee
Taking $f=H[v](x,\cdot)$ in \eqref{gibbsid}, we see that
{\color{black}%
\begin{equation}\label{e1}
	\Hc_t[v](x)=\max_{\varpi\in\Pc(U)}\big\{\Lc^\varpi v(x)+r^\varpi(x)-tD_{KL}(\varpi\|\nu)\big\},
\end{equation}
with $\Gamma_t[v](x,\cdot)=\mathcal{G}_t(H[v](x,\cdot))$ the unique maximizer, in view of \eqref{gibbs} and \eqref{eq:gibbsmeasure}.} Note also that replacing $f$ by $g\in\Cc(U)$ changes $t\ln\int_U e^{f/t}d\nu$ by at most $\|f-g\|_\infty$. The same estimate clearly holds for $\max_{a\in U}f(a)$.

\begin{Lemma}\label{ellhjb}
	For each $\lambda\geq 0$, \eqref{hjb} admits a unique classical solution $u$ with $\|u\|_p<\infty$. Moreover, $|u|\leq Mw_p$ and, for any $R>0$, $\|u\|_{\Cc^{2,\alpha_R}(\overline B_R)}\leq C_R$ for some $\alpha_R\in(0,1)$ and $C_R>0$ independent of $\lambda$.
\end{Lemma}

\begin{proof}
	For $x,P\in\R^d$ and a symmetric $d\times d$ matrix $Q$, write $\Hc_\lambda(x,P,Q)$ for the expression in \eqref{eq:score} with $H[v](x,a)$ therein replaced by $\frac12\tr(\Sigma(x,a)Q)+b(x,a)\cdot P+r(x,a)$. Let $\Fc_\lambda(Q,P,z,x):=\rho z-\Hc_\lambda(x,P,Q)$. By the observation following \eqref{gibbsid} and Assumption~\ref{ass:data}, for any $x,y\in B_R$, $P,P'\in\R^d$ and $N\geq 0$,
	\begin{align*}
		&\tfrac{\eta_0}2\tr N
		\leq \Fc_\lambda(Q,P,z,x)
		-\Fc_\lambda(Q+N,P,z,x)\leq C_R\tr N,\\
		&|\Fc_\lambda(Q,P,z,x)-\Fc_\lambda(Q,P',z,y)|
		\leq C_R\big[|P-P'|+(1+|P|+|Q|)|x-y|\big],\\
		&|\Fc_\lambda(0,0,0,x)|\leq F\sup_{B_R}w_p{\color{black},}
	\end{align*}
	where $C_R>0$ is independent of $\lambda$. {\color{black}By \eqref{eq:score} and \eqref{gibbsid}, $\Hc_\lambda$ is a supremum of affine functions of $Q$. Thus, $\Fc_\lambda$ is concave in $Q$ and has slope $\rho$ in $z$.}

{\color{black}%
	For each $n\in\N$, replace $x$ in $b,\sigma,r$ by its nearest point projection onto $\overline B_n$. As the projection is $1$-Lipschitz, the above estimates now hold on $\R^d$ with $R=n$. Thus, (a)--(c) in \cite[Section~3.1]{TZZ} hold for the resulting operator. As both growth bounds in (a) can be taken constant in the radius, (3.5) and (3.6) in \cite{TZZ} hold as well. For each fixed $\lambda\geq 0$, we obtain a bounded, locally $\Cc^{2,\alpha}$ solution $u_n$ on $\R^d$ by \cite[Theorem~3.6 (a), (c) and (3.7)]{TZZ}. Here and below, to conform with the sign in \cite[Definition~3.3]{TZZ}, we apply the regularity result to $-u_n$ with the operator $(Q,P,z,x)\mapsto-\Fc_\lambda(-Q,-P,-z,x)$, which is convex in $Q$ and satisfies the same estimates.

	Note that the projection does not increase $|x|$. Hence, \eqref{growth} and \eqref{weight} still hold with the same constants. As $D_{KL}(\nu\|\nu)=0$, $Mw_p$ and $-Mw_p$ are an upper and a lower solution, respectively. Since $u_n$ is bounded and $w_p(x)\to\infty$ as $|x|\to\infty$, comparison on sufficiently large balls gives $|u_n|\leq Mw_p$. Now fix $R>0$. For $n>2R$, $u_n$ solves \eqref{hjb} on $B_{2R}$. Extending the coefficients by projection onto $\overline B_{2R}$ and applying \cite[Lemma~3.4]{TZZ}, we obtain $\|u_n\|_{\Cc^{2,\alpha_R}(\overline B_R)}\leq C_R$, with $\alpha_R$ and $C_R$ independent of $n$ and $\lambda$. A diagonal argument gives a subsequence converging locally in $\Cc^2$ to a solution $u$ with the desired bounds.
}%

	Finally, given two such solutions $u$ and $\tilde u$, take $\pi=\Gamma_\lambda[u]$ for $\lambda>0$. For $\lambda=0$, take $\pi(x)=\delta_{\alpha(x)}$ with $\alpha(x)$ a Borel measurable maximizer of $H[u](x,\cdot)$. Then $(\rho-\Lc^\pi)(u-\tilde u)\leq 0$ and \eqref{comparison} gives $u\leq \tilde u$. Interchanging $u$ and $\tilde u$ yields the desired uniqueness.
\end{proof}

\subsection{Verification}\label{verificationsection}

{\color{black}%
	We first note that, for any Borel measurable $\alpha:\R^d\to U$, \eqref{eq:sde} with $\alpha_t=\alpha(X_t)$ admits a weak solution. Indeed, in \cite[Theorem~1]{MV}, take the coefficients to be $b^\alpha(x)$ and $\sigma^\alpha(x)$, independent of the additional variable $y$ therein. The initial state $x$ is deterministic and conditions (4) and (5) in \cite{MV} follow from Assumption~\ref{ass:data} (ii) and (iii). The same argument applies to the state equation in \eqref{eq:relaxed} under any relaxed feedback control $\pi$, as
$$
	|\sigma^\pi(x)|^2=\tr\Sigma^\pi(x)\leq S^2(1+|x|^2),\qquad
	\Sigma^\pi(x)\geq\eta_0 I_d.
$$
If $b^\pi$ and $\Sigma^\pi$ are locally H\"older continuous, uniqueness in law also follows by localization (see \cite[Chapters~6--7]{SV}).
}%

\begin{Lemma}\label{verification}
	Let $u$ be as in Lemma~\ref{ellhjb}. Then $u=V_\lambda$. For $\lambda>0$, $\Gamma_\lambda[V_\lambda]$ is an optimal relaxed feedback control for \eqref{eq:relvalue}. Moreover, the expected discounted reward of any relaxed control, with the entropy penalty removed, is bounded from above by $V_0$.
\end{Lemma}

\begin{proof}
{\color{black}%
	Let $\tau=T\wedge\tau_R$ be as in the proof of Lemma~\ref{lyap}. For $\lambda=0$, $\rho u\geq H[u](\cdot,a)$ for all $a\in U$. Hence, for any standard control $\alpha$, by It\^o's formula,
	$$
		u(x)\geq\E_x\bigg[\int_0^\tau e^{-\rho t}r(X_t,\alpha_t)dt+e^{-\rho\tau}u(X_\tau)\bigg].
	$$
	By weak existence, we may take $\alpha_t=\alpha^*(X_t)$ with $\alpha^*(x)$ a Borel measurable maximizer of $H[u](x,\cdot)$, in which case equality holds. Sending $R,T\to\infty$ and using \eqref{tail} and \eqref{stoppedweight} yield $u=V_0$. As $\rho u\geq\Lc^\varpi u+r^\varpi$ for all $\varpi\in\Pc(U)$, the same argument gives the asserted upper bound for relaxed controls.

	For $\lambda>0$, by \eqref{gibbsid}, $(\rho-\Lc^\varpi)u\geq r^\varpi-\lambda D_{KL}(\varpi\|\nu)$ for all $\varpi\in\Pc(U)$. Applying the same argument to any admissible relaxed control gives $u\geq V_\lambda$. Now take $\pi=\Gamma_\lambda[u]$. By \eqref{gibbs} and Lemma~\ref{ellhjb}, the density of $\pi(x,\cdot)$ with respect to $\nu$ is locally H\"older continuous in $x$, uniformly in $a$, and bounded away from zero and infinity on $\overline B_R\times U$ for each $R>0$. Thus, $b^\pi,\Sigma^\pi,r^\pi$ and $D_{KL}(\pi(\cdot)\|\nu)$ are locally H\"older continuous. As the above inequality for $(\rho-\Lc^\varpi)u$ becomes an equality at $x$ for $\varpi=\pi(x)$, It\^o's formula along the weak solution under $\pi$ gives
	\be\label{entverification}
		\lambda\E_x\bigg[\int_0^\tau e^{-\rho t}D_{KL}(\pi(X_t)\|\nu)dt\bigg]
		=\E_x\bigg[\int_0^\tau e^{-\rho t}r^\pi(X_t)dt+e^{-\rho\tau}u(X_\tau)\bigg]-u(x).
	\ee
	By \eqref{tail} and \eqref{stoppedweight}, the right hand side has a finite limit as $R,T\to\infty$. Monotone convergence on the left hand side gives the admissibility of $\pi$, and the limiting equality gives $u=V_\lambda$ and the optimality of $\pi$.
}%
\end{proof}

\subsection{Well-posedness of Policy Iteration}

At first glance, one may attempt to solve \eqref{eval} by imposing a growth condition on the entropy of $\pi^k$. In view of \eqref{gibbs}, this would in turn call for growth estimates on $D_xv^{k-1}$ and $D_x^2v^{k-1}$. The observation below allows us to circumvent this difficulty.

\begin{Lemma}\label{gibbsexistence}
	Let $\{\lambda_k\}_{k\in\N}$ be a nonincreasing sequence in $(0,\infty)$. Then Gibbs PI is well-defined and
	\be\label{monogibbs}
		-Mw_p(x)\leq v^1(x)\leq \cdots\leq v^k(x)\leq v^{k+1}(x)\leq Mw_p(x),\qquad\forall x\in\R^d,\ k\in\N.
	\ee
	Moreover, for each $k\in\N$, $v^k$ is locally $\Cc^{2,\alpha}$ and coincides with the value function associated with $\pi^k$ and $\lambda_k$.
\end{Lemma}

\begin{proof}
{\color{black}%
	As $\pi^1(x)=\nu$, \eqref{eval} for $k=1$ reduces to $(\rho-\Lc^\nu)v^1=r^\nu$. By \eqref{weight}, $\pm Mw_p$ are an upper and a lower solution, respectively. Solving this equation on $B_n$ with zero boundary condition, we obtain, by comparison and the interior Schauder estimate, a subsequence converging locally in $\Cc^2$ to a locally $\Cc^{2,\alpha}$ solution $v^1$ with $|v^1|\leq Mw_p$ (see \cite[Theorems~6.14 and~6.2]{GT}).

	Suppose we have obtained such a solution $v^k$ to \eqref{eval}. By \eqref{greedy}, \eqref{gibbsid} and \eqref{eval},
	\begin{align*}
		\Hc_{\lambda_{k+1}}[v^k]
		&=\Lc^{\pi^{k+1}}v^k+r^{\pi^{k+1}}-\lambda_{k+1}D_{KL}(\pi^{k+1}\|\nu)\\
		&\geq \rho v^k+(\lambda_k-\lambda_{k+1})D_{KL}(\pi^k\|\nu)\geq\rho v^k,
	\end{align*}
	where the last inequality follows from $\lambda_{k+1}\leq\lambda_k$. This, together with \eqref{weight}, yields
	$$
		(\rho-\Lc^{\pi^{k+1}})v^k\leq r^{\pi^{k+1}}-\lambda_{k+1}D_{KL}(\pi^{k+1}\|\nu)
		\leq(\rho-\Lc^{\pi^{k+1}})(Mw_p).
	$$
	As in the proof of Lemma~\ref{verification}, $b^{\pi^{k+1}},\Sigma^{\pi^{k+1}},r^{\pi^{k+1}}$ and $D_{KL}(\pi^{k+1}\|\nu)$ are locally H\"older continuous. Hence, solving \eqref{eval} for $k+1$ on $B_n$ with boundary value $v^k$, we obtain a solution between $v^k$ and $Mw_p$. Repeating the argument for $v^1$ gives a locally $\Cc^{2,\alpha}$ solution $v^{k+1}$ on $\R^d$ satisfying \eqref{monogibbs}.

	Uniqueness at each step follows from \eqref{comparison}. Finally, by \eqref{eval}, \eqref{entverification} holds with $(u,\pi,\lambda)$ replaced by $(v^k,\pi^k,\lambda_k)$. Letting $R,T\to\infty$ as in Lemma~\ref{verification} gives the desired admissibility and representation.
}%
\end{proof}

We next turn to standard PI. Note that the existence of a weak solution to \eqref{eq:sde} under a given feedback control and that of a strong solution to \eqref{eval} are two separate issues.

\begin{Lemma}\label{ordinaryexists}
	Given any Borel measurable $\alpha:\R^d\to U$, \eqref{eq:sde} admits a weak solution with $\alpha_t=\alpha(X_t)$. If \eqref{eval} with $\alpha^k=\alpha$ and $\lambda_k=0$ admits a solution as in Assumption~\ref{ass:evaluation}, it is unique, bounded in absolute value by $Mw_p$, and coincides with the value function under any such weak solution. For $d=1$, such a solution to \eqref{eval} always exists.
\end{Lemma}

\begin{proof}
{\color{black}%
	Weak existence was established at the beginning of Section~\ref{verificationsection}. Suppose $v^k$ solves \eqref{eval} as in Assumption~\ref{ass:evaluation}. Uniqueness and $|v^k|\leq Mw_p$ follow from \eqref{comparison} and \eqref{weight}. Along any weak solution under $\alpha$, the process $\widetilde W_t:=\int_0^t(\Sigma^\alpha(X_s))^{-1/2}\sigma^\alpha(X_s)dW_s$ is a $d$-dimensional Brownian motion, as its quadratic variation is $tI_d$. Thus, $dX_t=b^\alpha(X_t)dt+(\Sigma^\alpha(X_t))^{1/2}d\widetilde W_t$. Applying Dynkin's formula in \cite[Theorem~C.3]{deFeo} with a singleton action space, we obtain, for $\tau$ as in the proof of Lemma~\ref{lyap},
	$$
		v^k(x)=\E_x\bigg[\int_0^\tau e^{-\rho t}r^\alpha(X_t)dt+e^{-\rho\tau}v^k(X_\tau)\bigg].
	$$
	Indeed, the coefficients are Borel measurable and locally bounded, $\Sigma^\alpha\geq\eta_0I_d$ and the discounted reward is integrable by \eqref{tail}. The occupation estimate in \cite[Theorem~C.1]{deFeo} allows us to use \eqref{eval} even though it holds only a.e. The desired representation now follows by letting $R,T\to\infty$ and using \eqref{tail} and \eqref{stoppedweight}.

	Finally, let $d=1$. We apply \cite[Corollary~4.5]{LZ} on $\R$ with drift $b^\alpha$, diffusion coefficient $\sqrt{\Sigma^\alpha}$, discount rate $\rho$ and $h=r^\alpha$. Indeed, $(1+|b^\alpha|+\rho)/\Sigma^\alpha$ and $r^\alpha$ are locally bounded, $X$ is nonexplosive and, by \eqref{tail}, $\E_x[\int_0^\infty e^{-\rho t}|r^\alpha(X_t)|dt]\leq Mw_p(x)$. This gives (4.33) in \cite{LZ}. By \cite[(4.36)--(4.37)]{LZ}, the expected discounted reward under $\alpha$ is $\Cc^1$ with locally absolutely continuous derivative and satisfies \eqref{eval} a.e. It thus belongs to $W^{2,1}_{\rm loc}(\R)$ and has finite $\|\cdot\|_p$ norm, as desired.
}%
\end{proof}

\begin{proof}[{\bf Proof of Theorem~\ref{thm:solv}}]
	Part (i) follows from Lemmas~\ref{ellhjb} and \ref{verification}, while parts (ii) and (iii) follow from Lemmas~\ref{gibbsexistence} and \ref{ordinaryexists}, respectively.
\end{proof}

\begin{Remark}
	For any $d\in\N$, if $b^\alpha,\Sigma^\alpha$ and $r^\alpha$ are locally H\"older continuous for a standard feedback control $\alpha$, the argument for $v^1$ in Lemma~\ref{gibbsexistence} with $r^\alpha$ in place of $r^\nu$ yields a solution to \eqref{eval} in $\Cc^{2,\alpha_R}(\overline B_R)$ for each $R>0$ and some $\alpha_R\in(0,1)$.
\end{Remark}


\section{Proof of Theorem \ref{thm:conv}}\label{local}

Throughout this section and Section~\ref{rateproof}, let Assumption~\ref{ass:data} hold. We impose Assumption~\ref{ass:entropy} for Gibbs PI and Assumption~\ref{ass:evaluation} for standard PI. To facilitate the analysis of Gibbs PI with vanishing entropy regularization in Section~\ref{anneal}, we consider all three cases (a)--(c) in Section~\ref{model}, with $\{\lambda_k\}_{k\in\N}$ nonincreasing in (b). In the estimates common to the three cases, we take $\lambda=\lim_{k\to\infty}\lambda_k$. Thus, in (a) we estimate $V_\lambda-v^k$ for the given $\lambda>0$, whereas in both (b) and (c) we estimate $V_0-v^k$.

Our starting point is the following observation. While $v^{k+1}-v^k$ and $V_\lambda-v^k$ satisfy two different linear equations, the right hand sides of {\it both} equations can be used to estimate $V_\lambda-v^k$.

\subsection{Estimates of the Bellman Residual and the Value Functions}

For standard PI, we associate with $\alpha^k$ the relaxed feedback control $\pi^k(x)=\delta_{\alpha^k(x)}$. This allows us to write $\Lc^{\pi^k}$ for the generator in \eqref{eval} in all three cases, as $\Lc^{\pi^k}=\Lc^{\alpha^k}$ in (c).
In view of \eqref{hjb}, the Hamiltonian used in \eqref{greedy} agrees with that for $V_\lambda$ in (a) and (c). In (b), however, we use $\Hc_{\lambda_{k+1}}$ in \eqref{greedy}, while $V_0$ satisfies $\rho V_0=\Hc_0[V_0]$. Let
\be\label{bias}
	B_k:=\rho V_\lambda-\Hc_{\lambda_{k+1}}[V_\lambda]=
	\begin{cases}
		0,&\hbox{if }\lambda_k\equiv\lambda>0,\\
		\Hc_0[V_0]-\Hc_{\lambda_{k+1}}[V_0],&\hbox{if }0<\lambda_k \searrow 0,\\
		0,&\hbox{if }\lambda_k\equiv0.
	\end{cases}
\ee
Note that $B_k\geq 0$ by \eqref{eq:score} and $D_{KL} (\varpi \| \nu)\geq 0$ for any $\varpi\in\Dc(U)$.

\begin{Lemma}\label{switch}
	For each $k\in\N$, we have $v^k\leq v^{k+1}\leq V_\lambda$ on $\R^d$. Moreover, the following hold a.e.\ on $\R^d$ for standard PI and everywhere on $\R^d$ for Gibbs PI.
	\begin{align}
		(\rho-\Lc^{\pi^{k+1}})(v^{k+1}-v^k)&=\Hc_{\lambda_{k+1}}[v^k]-\rho v^k\geq 0,\label{eq:R}\\
		(\rho-\Lc^{\pi^k})(V_\lambda-v^k)&\geq 0.\label{eq:g}
	\end{align}
	There exists a Borel measurable $\pit^k:\R^d\to\Pc(U)$ such that
	\be\label{eq:switch}
		(\rho-\Lc^{\pit^k})(V_\lambda-v^k)
		\leq\min\big\{\Hc_{\lambda_{k+1}}[v^k]-\rho v^k,\,(\rho-\Lc^{\pi^k})(V_\lambda-v^k)\big\}+B_k.
	\ee
	For Gibbs PI, we further have
	\be\label{residualKL}
		\Hc_{\lambda_{k+1}}[v^k]-\rho v^k=\lambda_{k+1} D_{KL}(\pi^k\|\pi^{k+1})
		+(\lambda_k-\lambda_{k+1})D_{KL}(\pi^k\|\nu).
	\ee
	In particular, for $\lambda_k\equiv\lambda>0$,
	\be\label{lossKL}
		(\rho-\Lc^{\pi^k})(V_\lambda-v^k)(x)=\lambda D_{KL}(\pi^k(x)\|\pi_\lambda^*(x)),\qquad x\in\R^d.
	\ee

	Finally, given $D=B_r(z)$, there exist $\gamma\in(0,1)$ and $C>0$, depending only on $d,r$ and the bounds on the coefficients in Lemma~\ref{linear} below, such that, for all $k\in\N$,
	\begin{align}
		&\int_D\big(\Hc_{\lambda_{k+1}}[v^k]-\rho v^k\big)^\gamma dx
		\leq C\big(v^{k+1}(z)-v^k(z)\big)^\gamma,\label{respower}\\
		&\int_D\big((\rho-\Lc^{\pi^k})(V_\lambda-v^k)+|D_x(V_\lambda-v^k)|+|D_x^2(V_\lambda-v^k)|\big)^\gamma dx\leq C\big(V_\lambda(z)-v^k(z)\big)^\gamma.\label{derpower}
	\end{align}
\end{Lemma}

\begin{proof}
	For standard PI, it follows from \eqref{eval} and \eqref{greedy} that $\Hc_0[v^k]\geq H[v^k](\cdot,\alpha^k)=\rho v^k$ a.e.\ on $\R^d$. For Gibbs PI, by \eqref{greedy}, \eqref{gibbsid} and the fact that $\lambda_{k+1}\leq\lambda_k$, we have
	\begin{align*}
		\Hc_{\lambda_{k+1}}[v^k]
		&=\Lc^{\pi^{k+1}}v^k+r^{\pi^{k+1}}-\lambda_{k+1}D_{KL}(\pi^{k+1}\|\nu)
		\geq\Lc^{\pi^k}v^k+r^{\pi^k}-\lambda_kD_{KL}(\pi^k\|\nu)=\rho v^k .
	\end{align*}
	It follows from \eqref{eval} with $k+1$ in place of $k$ that $\Hc_{\lambda_{k+1}}[v^k]=\Lc^{\pi^{k+1}}(v^k-v^{k+1})+\rho v^{k+1}$ in either case, which gives \eqref{eq:R}. For Gibbs PI, taking $t=\lambda_{k+1}$, $f=H[v^k](x,\cdot)$ and $\varpi=\pi^k(x)$ in \eqref{gibbsid} then combining with \eqref{eval} yields \eqref{residualKL}.

	To see \eqref{eq:g}, consider first $\lambda_k\equiv\lambda>0$. By \eqref{eval}, \eqref{hjb} and \eqref{gibbsid},
	\begin{align*}
		(\rho-\Lc^{\pi^k})(V_\lambda-v^k)
		&=\Hc_\lambda[V_\lambda]-\Lc^{\pi^k}V_\lambda-r^{\pi^k}+\lambda D_{KL}(\pi^k\|\nu)
		=\lambda D_{KL}(\pi^k\|\pi_\lambda^*)\geq 0,
	\end{align*}
	which also gives \eqref{lossKL}. For $\lambda_k\equiv0$, we have $(\rho-\Lc^{\alpha^k})(V_0-v^k)=\Hc_0[V_0]-H[V_0](\cdot,\alpha^k)\geq 0$. For $0<\lambda_k \searrow 0$, we obtain from \eqref{eval} and \eqref{hjb} that
	\be\label{gapordinary}
		\begin{aligned}
			(\rho-\Lc^{\pi^k})(V_0-v^k)(x)
			=\max_{a\in U}H[V_0](x,a)-\int_U H[V_0](x,a)\pi^k(x,da)
			+\lambda_k D_{KL}(\pi^k(x)\|\nu)\geq 0.
		\end{aligned}
	\ee
	Then applying \eqref{comparison} to $v^k-v^{k+1}$ and $v^k-V_\lambda$ gives the desired ordering.

	For \eqref{eq:switch}, let $\pi^{*,k}=\Gamma_\lambda[V_\lambda]$ for $\lambda_k\equiv\lambda>0$ and $\pi^{*,k}=\Gamma_{\lambda_{k+1}}[V_0]$ for $0<\lambda_k \searrow 0$. For $\lambda_k\equiv0$, take $\pi^{*,k}(x)=\delta_{\alpha^*(x)}$, where $\alpha^*(x)$ is a Borel measurable maximizer of $H[V_0](x,\cdot)$. By \eqref{gibbsid} for Gibbs PI and the definition of $\Hc_0$ for standard PI,
	$$
		\Hc_{\lambda_{k+1}}[V_\lambda]-\Hc_{\lambda_{k+1}}[v^k]
		\leq\Lc^{\pi^{*,k}}(V_\lambda-v^k).
	$$
	Hence, by \eqref{bias},
	$$
		(\rho-\Lc^{\pi^{*,k}})(V_\lambda-v^k)\leq B_k+\Hc_{\lambda_{k+1}}[v^k]-\rho v^k.
	$$
	As $B_k\geq 0$, \eqref{eq:switch} follows upon taking $\pit^k=\pi^{*,k}$ on the set where $\Hc_{\lambda_{k+1}}[v^k]-\rho v^k\leq(\rho-\Lc^{\pi^k})(V_\lambda-v^k)$ and $\pit^k=\pi^k$ elsewhere.

	Finally, applying \eqref{source} in Lemma~\ref{linear} below to \eqref{eq:R} readily yields \eqref{respower}. To obtain \eqref{derpower}, we follow the proof of \cite[Theorem~1.1]{Krylov} and perturb both the drift and the covariance matrix in \eqref{eq:g}. Specifically, take $\zeta=\eta_0/8$ and let
	$$
		Q:=\frac12 \Sigma^{\pi^k}-\zeta\frac{D_x^2(V_\lambda-v^k)}{|D_x^2(V_\lambda-v^k)|},\qquad
		b':=b^{\pi^k}-\zeta\frac{D_x(V_\lambda-v^k)}{|D_x(V_\lambda-v^k)|},
	$$
	with the convention $0/0=0$. As the operator norm of a matrix is bounded by its Frobenius norm, $Q\geq (\eta_0/4)I_d$. For $\Ac$ associated with $(Q,b')$ as in Lemma~\ref{linear}, a direct calculation using \eqref{eq:g} gives $(\rho-\Ac)(V_\lambda-v^k)=(\rho-\Lc^{\pi^k})(V_\lambda-v^k)+\zeta\big(|D_x^2(V_\lambda-v^k)|+|D_x(V_\lambda-v^k)|\big)\geq 0$. Another application of \eqref{source} yields \eqref{derpower}. Note that one may use a common local ellipticity bound in place of $\eta_0$ and take the same $\gamma$ for the two estimates by including the perturbed coefficients in Lemma~\ref{linear}.
\end{proof}

Note that $\pit^k$ serves only to specify the coefficients of the linear operator in \eqref{eq:switch}. In particular, the argument does not rely on the existence of a weak solution under $\pit^k$.

Let us recall two estimates for linear elliptic equations. For our subsequent use in Section~\ref{rateproof}, it is important that the constants below do not depend on a strictly positive lower bound for the zeroth order coefficient.

\begin{Lemma}\label{linear}
	Take $D=B_r(z)$ and set $\Ac v:=\tr(QD_x^2v)+b'\cdot D_xv$, where $Q,b'$ and $c$ are measurable on $D$ and satisfy $l I_d\leq Q\leq L I_d$, $|b'|\leq L$ and $0\leq c\leq L$ for some $0<l\leq L$. Then there exist constants $C>0$ and $\gamma\in(0,1)$ depending only on $d,l,L,r$ such that, for any $v\in\Cc(\overline D)\cap W^{2,d}_{\text{loc}}(D)$,
	\begin{align}
		\sup_D v&\leq \sup_{\partial D}v^+
		+C\|((c-\Ac)v)^+\|_{L^d(D)},\label{abp}\\
		\int_D f^\gamma\,dx&\leq C v(z)^\gamma
		\quad\text{if }v\geq 0\text{ on }\overline D,\quad
		(c-\Ac)v=f\geq 0 .\label{source}
	\end{align}
\end{Lemma}

\begin{proof}
	Extending $Q$ and $b'$ outside $D$ by $lI_d$ and zero respectively keeps the ellipticity bounds and yields that $\|b'\|_{L^d(\R^d)}\leq L\Leb(D)^{1/d}$. Then, \eqref{abp} follows from \cite[Theorem~2.1]{ABP} with exponent $d$. 

		To see \eqref{source}, suppose that $v\geq 0$ on $\overline D$ and $(c-\Ac)v=f\geq 0$ in $D$. Define $\widehat v(y):=v(z+ry)$ for $y\in\overline B_1$. Then $\widehat v\in\Cc(\overline B_1)\cap W^{2,d}_{\rm loc}(B_1)$. By $D_y\widehat v(y)=rD_xv(z+ry)$ and $D_y^2\widehat v(y)=r^2D_x^2v(z+ry)$, we have that
	\begin{align*}
		&\tr\big(Q(z+ry)D_y^2\widehat v(y)\big)
		+rb'(z+ry)\cdot D_y\widehat v(y)-r^2c(z+ry)\widehat v(y)\\
		&=r^2\big((\Ac-c)v\big)(z+ry)
		=-r^2f(z+ry)\leq 0,\qquad\hbox{for a.e. }y\in B_1.
	\end{align*}
	Then by applying \cite[Lemma~1.7]{Krylov} to the above equation with $g=0$ and $r^2f(z+ry)$ in place of $f$ therein, we obtain, for some $\gamma\in(0,1]$ and $C>0$ depending only on $d,l,L,r$ that
	\begin{align*}
		\int_{B_1}\big(r^2f(z+ry)\big)^\gamma dy
		&\leq C\bigg((\widehat v^+(0))^\gamma
		+\sup_{\partial B_1}(\widehat v^-)^\gamma\bigg)
		=Cv(z)^\gamma,
	\end{align*}
	where the last equality follows from $\widehat v\geq 0$ on $\overline B_1$ and $\widehat v(0)=v(z)$. Then the change of variables $x=z+ry$ gives
	$$
	\int_D f(x)^\gamma dx
	=r^{d-2\gamma}\int_{B_1}\big(r^2f(z+ry)\big)^\gamma dy
	\leq Cr^{d-2\gamma}v(z)^\gamma,
	$$
	which yields \eqref{source}. Also, by H\"older's inequality, for any $\gamma'\in(0,\gamma)$,
	$$
	\int_D f(x)^{\gamma'}dx
	\leq\Leb(D)^{1-\gamma'/\gamma}
	\bigg(\int_D f(x)^\gamma dx\bigg)^{\gamma'/\gamma}
	\leq C'v(z)^{\gamma'}.
	$$
	Thus, we may always take $\gamma\in(0,1)$ in \eqref{source}.
\end{proof}

\subsection{Logarithmic Growth of the Entropy}

To apply \eqref{abp} to \eqref{eq:switch}, we need to estimate the minimum in \eqref{eq:switch} in $L^d$. In view of \eqref{respower}, it suffices to obtain a uniform bound on the higher moments of $(\rho-\Lc^{\pi^k})(V_\lambda-v^k)$. For Gibbs PI, this calls for an estimate of the entropy term. In the following lemma, we make explicit the dependence on the entropy parameter and the Lipschitz constant. For related estimates, see \cite{HWZ,TWZ}, \cite[Lemma~4.4]{DWYZ} and \cite[Lemma~5.1]{WWY}. Recall $\mathcal{G}_t(f)$ defined in \eqref{eq:gibbsmeasure}.

\begin{Lemma}\label{soft}
	Let Assumption~\ref{ass:entropy} (ii) hold. Given a Lipschitz function $f:U\to\R$ with Lipschitz constant $L_f$, we have, for all $t>0$,
	\begin{align}
		0\leq t D_{KL}(\mathcal{G}_t(f)\|\nu)
		&\leq \max_U f-t\ln\int_U e^{f/t}\,d\nu
		\leq C t\big(1+{\color{black}[(\ln(1/t))\vee0]}+\ln(1+L_f)\big).\label{log}
	\end{align}
	Here $C>0$ is independent of $t$ and $f$. Under Assumption~\ref{ass:entropy} (i), the last upper bound can be replaced by $t\ln(1/\nu_{\min})$, where $\nu_{\min}:=\min_{a\in U}\nu(\{a\})$.
\end{Lemma}

\begin{proof}
	Applying \eqref{gibbsid} with $\varpi=\mathcal{G}_t(f)$  yields the first two inequalities in \eqref{log}. Now take $a^*\in\argmax_{a\in U}f(a)$ and $r:=\min\{\gamma/2,t/(1+L_f)\}$, with $\gamma$ as in Assumption~\ref{ass:entropy} (ii). As $f(a)\geq f(a^*)-t$ for all $a\in B_r(a^*)\cap U$, \eqref{mass} implies $\int_U e^{f/t}d\nu\geq e^{f(a^*)/t-1}\nu(B_r(a^*)\cap U)\geq e^{f(a^*)/t-1}\iota r^\beta$. Taking logarithms on both sides and using $\ln(1/r)\leq {\color{black}[(\ln(2/\gamma))\vee0]}+{\color{black}[(\ln(1/t))\vee0]}+\ln(1+L_f)$ yields \eqref{log}. For $U$ finite, it suffices to use $\int_U e^{f/t}d\nu\geq e^{f(a^*)/t}\nu(\{a^*\})$.
\end{proof}

\begin{Lemma}\label{moments}
	Let $D=B_r(z)$ and $\gamma$ be as in Lemma~\ref{switch}. Then
	\be\label{gmom}
		\sup_{k\in\N}\int_D \big((\rho-\Lc^{\pi^k})(V_\lambda-v^k)(x)\big)^l dx\leq C_{D,l}<\infty,\quad\forall l\in[1,\infty).
	\ee
	Moreover, for any $0<\eps<\min\{\gamma,d/2\}$ and $k\in\N$, we have
	\be\label{hest}
		\begin{aligned}
			&\big\|\min\big\{\Hc_{\lambda_{k+1}}[v^k]-\rho v^k,\,(\rho-\Lc^{\pi^k})(V_\lambda-v^k)\big\}\big\|_{L^d(D)}
			\leq C_D\big(v^{k+1}(z)-v^k(z)\big)^{\eps/d}.
		\end{aligned}
	\ee
	For Gibbs PI, given $\bar\lambda>0$, the constants can be chosen uniformly over the above sequences with $\lambda_1\leq \bar\lambda$.
\end{Lemma}

\begin{proof}
	By Theorem~\ref{thm:solv} (i), $V_\lambda,D_xV_\lambda$ and $D_x^2V_\lambda$ are bounded on $\overline D$, uniformly in the entropy parameter. In view of \eqref{eval} and \eqref{eq:g}, we have $0\leq(\rho-\Lc^{\alpha^k})(V_0-v^k)\leq C_D$ a.e.\ for standard PI, while for Gibbs PI,
	\be\label{glocal}
		0\leq (\rho-\Lc^{\pi^k})(V_\lambda-v^k)(x)\leq C_D+\lambda_k D_{KL}(\pi^k(x)\|\nu),\qquad\forall x\in D,\ k\in\N.
	\ee
	As $\pi^1(x)=\nu$, the second term vanishes for $k=1$. For $U$ finite, this term is bounded by $\bar\lambda\ln(1/\nu_{\min})$. Suppose now that Assumption~\ref{ass:entropy} (ii) holds and $k\geq 2$. For each $x\in D$, the Lipschitz constant of $a\mapsto H[v^{k-1}](x,a)$ is bounded by $C_D(1+|D_xv^{k-1}(x)|+|D_x^2v^{k-1}(x)|)$. Applying \eqref{log} with $t=\lambda_k$ and recalling $\sup_{0<t\leq \bar\lambda}\omega(t)<\infty$, we get
	\be\label{entlocal}
		\lambda_k D_{KL}(\pi^k\|\nu)\leq
		C_D+C\bar\lambda
		\ln(1+|D_xv^{k-1}|+|D_x^2v^{k-1}|).
	\ee
	On the other hand, as $V_\lambda(z)-v^j(z)\leq 2Mw_p(z)$ for all $j\in\N$, \eqref{derpower} and Theorem~\ref{thm:solv} (i) give $\sup_{j\in\N}\int_D(|D_xv^j|+|D_x^2v^j|)^\gamma dx\leq C_D$. This, along with \eqref{glocal}, \eqref{entlocal} and $\ln^l(1+y)\leq C_{\gamma,l}(1+y^\gamma)$ for all $y\geq 0$, yields \eqref{gmom}.

	Finally, as $\min\{a,b\}^d\leq a^\eps b^{d-\eps}$ for all $a,b\geq 0$, by H\"older's inequality,
	\begin{align*}
		&\int_D\min\big\{\Hc_{\lambda_{k+1}}[v^k]-\rho v^k,\,(\rho-\Lc^{\pi^k})(V_\lambda-v^k)\big\}^d dx\\
		&\leq\bigg(\int_D\big(\Hc_{\lambda_{k+1}}[v^k]-\rho v^k\big)^\gamma dx\bigg)^{\eps/\gamma}
		\bigg(\int_D\big((\rho-\Lc^{\pi^k})(V_\lambda-v^k)\big)^{\frac{(d-\eps)\gamma}{\gamma-\eps}}dx\bigg)^{\frac{\gamma-\eps}{\gamma}}\\
		&\leq C_D\big(v^{k+1}(z)-v^k(z)\big)^\eps,
	\end{align*}
	where the last inequality follows from \eqref{respower} and \eqref{gmom}. And \eqref{hest} follows.
\end{proof}

Note that the constant in \eqref{hest} does not depend on the H\"older norms of the coefficients under $\pi^k$. Indeed, for a fixed ball, it suffices to have common bounds as in Lemma~\ref{linear}, on the rewards and value functions, on the first two derivatives of $V_\lambda$ and in \eqref{entlocal}. The Lipschitz constant in the action variable enters only through \eqref{entlocal}. We will make use of this observation in Section~\ref{rateproof}.

\subsection{Convergence of the Value Functions and the Policies}

\begin{Proposition}\label{ballconv}
	For any $0<\eta\leq \eta_0$ and $R\geq 1$, there exist $\theta_R,C_R>0$ such that
	\be\label{ballest}
	\|V_\lambda-v^k\|_{p+\eta}\leq \frac{C}{(1+R^2)^{\eta/2}}+
	C_R\bigg(k^{-\theta_R}+\sup_{j\geq \lfloor k/2\rfloor}\|B_j\|_{L^\infty(B_R)}\bigg),\qquad k\geq 2,
	\ee
	where $C>0$ is independent of $R$ and $k$.
\end{Proposition}

\begin{proof}
	Fix $i\in\N$. By Theorem~\ref{thm:solv} and Lemma~\ref{switch}, 
	$$0\leq V_\lambda(x)-v^i(x)\leq 2Mw_p(x)=2M \frac{w_{p+\eta}(x)}{(1+|x|^2)^{\eta/2}}
	\leq\frac{2Mw_{p+\eta}(x)}{(1+R^2)^{\eta/2}},\quad \forall  |x|\geq R.$$ On the other hand, by \eqref{weight} and \eqref{eq:switch},
	\begin{align*}
		&(\rho-\Lc^{\pit^i})\bigg(V_\lambda-v^i-\frac{2M}{(1+R^2)^{\eta/2}}w_{p+\eta}\bigg)\leq\min\big\{\Hc_{\lambda_{i+1}}[v^i]-\rho v^i,\,(\rho-\Lc^{\pi^i})(V_\lambda-v^i)\big\}+B_i\quad\hbox{in }B_R.
	\end{align*}
	Note that $V_\lambda-v^i-\frac{2M}{(1+R^2)^{\eta/2}}w_{p+\eta}\leq 0$ on $\partial B_R$.
	Then, by applying \eqref{abp} to $V_\lambda-v^i-\frac{2M}{(1+R^2)^{\eta/2}}w_{p+\eta}$ with $D=B_R$, $c=\rho$ and $\Ac=\Lc^{\pit^i}$, and recalling from \eqref{bias}--\eqref{eq:g} that all the terms on the right hand side of the above differential inequality are nonnegative, we obtain that
	\begin{align*}
		&\sup_{x\in B_R}\bigg(V_\lambda(x)-v^i(x)
		-\frac{2Mw_{p+\eta}(x)}{(1+R^2)^{\eta/2}}\bigg)\\
		&\leq C_R\big\|\min\big\{\Hc_{\lambda_{i+1}}[v^i]-\rho v^i,\,
		(\rho-\Lc^{\pi^i})(V_\lambda-v^i)\big\}\big\|_{L^d(B_R)}
		+C_R\|B_i\|_{L^d(B_R)}\\
		&\leq C_R\big((v^{i+1}(0)-v^i(0))^{\theta_R}
		+\|B_i\|_{L^\infty(B_R)}\big),
	\end{align*}
	where in the last inequality we used \eqref{hest} with $D=B_R(0)$ and the fact that $\|B_i\|_{L^d(B_R)}\leq\Leb(B_R)^{1/d}\|B_i\|_{L^\infty(B_R)}$. Here $\theta_R=\eps/d$ for any fixed $0<\eps<\min\{\gamma,d/2\}$, with $\gamma$ as in Lemma~\ref{switch} for $D=B_R(0)$. Combining the above with the estimate for $|x|\geq R$, we get, for all $x\in\R^d$,
	$$
	V_\lambda(x)-v^i(x)\leq\frac{2Mw_{p+\eta}(x)}{(1+R^2)^{\eta/2}}
	+C_R\big((v^{i+1}(0)-v^i(0))^{\theta_R}
	+\|B_i\|_{L^\infty(B_R)}\big).
	$$
	Now for any $k\geq 2$, by Lemma~\ref{switch} and Theorem~\ref{thm:solv},
	\begin{align*}
		\sum_{i=\lfloor k/2\rfloor}^{k-1}(v^{i+1}(0)-v^i(0))\leq V_\lambda(0)-v^1(0)\leq 2M.
	\end{align*}
	As there are $k-\lfloor k/2\rfloor\geq k/2$ terms in the above summation, there exists $\lfloor k/2\rfloor\leq i<k$ such that $v^{i+1}(0)-v^i(0)\leq 4M/k$. We obtain, for such an $i$ that, 
	\begin{align*}
		0\leq V_\lambda(x)-v^k(x)
		&\leq V_\lambda(x)-v^i(x)
		\leq\frac{2Mw_{p+\eta}(x)}{(1+R^2)^{\eta/2}}
		+C_R\bigg(k^{-\theta_R}
		+\sup_{j\geq\lfloor k/2\rfloor}\|B_j\|_{L^\infty(B_R)}\bigg)\quad \forall x\in \R^d.
	\end{align*}
	Then dividing both sides by $w_{p+\eta}(x)\geq 1$ and taking the supremum over $x\in\R^d$ yield \eqref{ballest}.
\end{proof}

\begin{proof}[{\bf Proof of Theorem~\ref{thm:conv}}]
	As $B_j=0$ for all $j\in\N$, sending first $k\to\infty$ and then $R\to\infty$ in \eqref{ballest} gives the convergence in \eqref{mainconv} for $0<\eta\leq \eta_0$, and hence for any $\eta>0$. The monotonicity follows from Lemma~\ref{switch}, while \eqref{mainjets} follows from \eqref{derpower} with $D=B_R$.
	
	{\bf Part (i).} Take any subsequence of $\{\alpha^{k+1}\}_{k\in\N}$. By \eqref{mainjets}, along a further subsequence (without relabeling), $D_xv^k$ and $D_x^2v^k$ converge a.e.\ on $B_R$ to $D_xV_0$ and $D_x^2V_0$, respectively. For each such $x$, $H[v^k](x,\cdot)\to H[V_0](x,\cdot)$ uniformly on $U$. By \eqref{greedy} and the compactness of $U$, any limit point of $\{\alpha^{k+1}(x)\}_{k\in\N}$ maximizes $H[V_0](x,\cdot)$ for a.e.\ $x$. The uniqueness assumption then gives a.e.\ convergence along the further subsequence. As the initial subsequence is arbitrary, the desired convergence in measure follows.
	
	{\bf Part (ii).} By Pinsker's inequality and \eqref{lossKL}, $\|\pi^k(x)-\pi_\lambda^*(x)\|_{\rm TV}^2\leq (\rho-\Lc^{\pi^k})(V_\lambda-v^k)(x)/(2\lambda)$. It then follows from \eqref{derpower} that
	\begin{align*}
		\int_{B_R}\|\pi^k(x)-\pi_\lambda^*(x)\|_{\rm TV}^{2\gamma_R}dx
		&\leq (2\lambda)^{-\gamma_R}\int_{B_R}\big((\rho-\Lc^{\pi^k})(V_\lambda-v^k)\big)^{\gamma_R}dx
		\leq C_{R,\lambda}\big(V_\lambda(0)-v^k(0)\big)^{\gamma_R}.
	\end{align*}
	For $1\leq l<2\gamma_R$, applying H\"older's inequality on $B_R$ and using the above estimate, we get
	\begin{align*}
		\int_{B_R}\|\pi^k(x)-\pi_\lambda^*(x)\|_{\rm TV}^l dx
		&\leq \Leb(B_R)^{1-\frac{l}{2\gamma_R}}
		\bigg(\int_{B_R}\|\pi^k(x)-\pi_\lambda^*(x)\|_{\rm TV}^{2\gamma_R}dx\bigg)^{\frac{l}{2\gamma_R}}\\
		&\leq C_{R,\lambda,l}\big(V_\lambda(0)-v^k(0)\big)^{l/2}.
	\end{align*}
	Then the convergence follows from \eqref{mainconv}, which completes the proof of \eqref{maintv}.
\end{proof}


\section{Weighted Algebraic Convergence Rates}\label{rateproof}

A closer look at \eqref{ballest} shows that both $C_R$ and $\theta_R$ depend on the bounds on the drift and the eigenvalues of the covariance matrix on $B_R$. As $R\to\infty$, $C_R$ may tend to infinity and $\theta_R$ may even tend to zero. How can one deduce a rate of convergence on the entire $\R^d$ from a local estimate such as \eqref{hest}?

Our idea is to apply \eqref{hest} on a suitably chosen neighborhood of each $z\in\R^d$, with $z$ itself as the center. By a change of variables, we will show that the constants in the resulting estimate can be taken independently of $z$. The significance of having $z$ as the center will become clear in the proof of Lemma~\ref{recurrence} below. Throughout this section we impose Assumption~\ref{ass:rate} in addition to the assumptions in Section~\ref{local}. We retain $B_k$ in \eqref{bias} for our subsequent analysis of vanishing entropy regularization.

\subsection{A Change of Variables}

Fix $z\in\R^d$ and let $s:=\sqrt{1+|z|^2}$. Given any fixed $a_0\in U$, consider the change of variables $x=z+Ty$, where the matrix $T$ and a constant $\tau>0$ are chosen as follows for parts (i) and (ii) of Theorem~\ref{thm:rates}, respectively,
\be\label{coordinates}
	(T,\tau):=\begin{cases}
	\big(\Sigma(z,a_0)^{1/2}/s,s\big),&\hbox{under \eqref{compA}},\\
	(sI_d,1),&\hbox{under \eqref{compB}}.
\end{cases}
\ee
For any $v:\R^d\to\R$, let $\widehat v(y):=v(z+Ty)/w_p(z)$. In particular, $\widehat V_\lambda(y)=V_\lambda(z+Ty)/w_p(z)$ and $\widehat v^k(y)=v^k(z+Ty)/w_p(z)$. With $x=z+Ty$, define
\be\label{scaled}
\begin{aligned}
	\widehat\sigma(y,a)&=\tau^{-1}T^{-1}\sigma(x,a),&
	\widehat \Sigma(y,a)&=\tau^{-2}T^{-1}\Sigma(x,a)T^{-\top},\\
	\widehat b(y,a)&=\tau^{-2}T^{-1}b(x,a),&
	\widehat r(y,a)&=\frac{r(x,a)}{\tau^2 w_p(z)},\\
	\widehat\rho&=\rho/\tau^2,&
	\widehat\lambda_j&=\lambda_j/(\tau^2 w_p(z)).
\end{aligned}
\ee
We use $\widehat H$ and $\widehat{\Hc}$ for the expressions in \eqref{eq:score} associated with \eqref{scaled}. As $D_y\widehat v(y)=T^\top D_xv(x)/w_p(z)$ and $D_y^2\widehat v(y)=T^\top D_x^2v(x)T/w_p(z)$, a direct calculation yields
\be\label{scaledid}
\widehat H[\widehat v](y,a)=
\frac{H[v](x,a)}{\tau^2w_p(z)},\qquad
\widehat{\Hc}_{\widehat\lambda_j}[\widehat v](y)=
\frac{\Hc_{\lambda_j}[v](x)}{\tau^2w_p(z)}.
\ee
In particular, $\pih^j(y):=\pi^j(z+Ty)$ is the relaxed feedback control associated with the $j$th iteration in the new variables. Indeed, for Gibbs PI, the two factors $1/(\tau^2w_p(z))$ in the numerator and denominator of $\widehat H[\widehat v]/\widehat\lambda_j$ cancel out. For standard PI, $\pih^j(y)=\delta_{\alpha^j(z+Ty)}$. By denoting by $\widehat\Lc^{\pih^j}$ the generator associated with \eqref{scaled} and $\pih^j$, we obtain
\begin{align*}
	\widehat{\Hc}_{\widehat\lambda_{k+1}}[\widehat v^k](y)-\widehat\rho\widehat v^k(y)
	&=\frac{\Hc_{\lambda_{k+1}}[v^k](x)-\rho v^k(x)}{\tau^2w_p(z)},\\
	(\widehat\rho-\widehat\Lc^{\pih^k})(\widehat V_\lambda-\widehat v^k)(y)
	&=\frac{(\rho-\Lc^{\pi^k})(V_\lambda-v^k)(x)}{\tau^2w_p(z)}.
\end{align*}

\begin{Lemma}\label{scaleddata}
There exist $r_0\in(0,1/4)$ and $c,C>0$ independent of $z\in\R^d$ such that, for any $(y,a)\in B_{2r_0}\times U$ and $x=z+Ty$,
\be\label{common}
	c s\leq \sqrt{1+|x|^2}\leq C s,\qquad
	cI_d\leq \widehat \Sigma(y,a)\leq C I_d,\qquad
	|\widehat b(y,a)|+|\widehat r(y,a)|\leq C .
\ee
Moreover, $\widehat \Sigma(\cdot,a)$, $\widehat b(\cdot,a)$ and $\widehat r(\cdot,a)$ are Lipschitz on $B_{2r_0}$, uniformly in $z$ and $a$. Under Assumption~\ref{ass:entropy} (ii) and \eqref{actionLip}, their Lipschitz constants in $a$ are bounded by $C(1+s)$ under \eqref{compA} and by $C$ under \eqref{compB}.
\end{Lemma}

\begin{proof}
By Assumption~\ref{ass:data} (ii) and (iii), $|\Sigma(z,a_0)^{1/2}|\leq Ss$ and $\|\Sigma(z,a_0)^{-1/2}\|_{\mathrm{op}}\leq \eta_0^{-1/2}$. Hence, $\|T\|_{\mathrm{op}}\leq S$ under \eqref{compA} and $\|T\|_{\mathrm{op}}=s$ under \eqref{compB}. As $x\mapsto\sqrt{1+|x|^2}$ is $1$-Lipschitz, taking $r_0>0$ small enough gives $s/2\leq \sqrt{1+|z+Ty|^2}\leq 3s/2$ for all $y\in B_{2r_0}$ in either case.

{\bf Case 1.} Suppose \eqref{compA} holds. By \eqref{scaled}, $\widehat\sigma(y,a)=\Sigma(z,a_0)^{-1/2}\sigma(z+Ty,a)$. Hence, by \eqref{compA} and Assumption~\ref{ass:rate},
\bee
	\begin{aligned}
		C_*^{-1}I_d&\leq \widehat \Sigma(0,a)=\Sigma(z,a_0)^{-1/2}\Sigma(z,a)\Sigma(z,a_0)^{-1/2}\leq C_*I_d,\\
		|\widehat\sigma(y,a)-\widehat\sigma(y',a)|&\leq C\|\Sigma(z,a_0)^{-1/2}\|_{\mathrm{op}}\|T\|_{\mathrm{op}}|y-y'|\leq C|y-y'|.
	\end{aligned}
\eee
It follows that $\widehat\sigma$ is uniformly bounded on $B_{2r_0}\times U$ and $|\widehat \Sigma(y,a)-\widehat \Sigma(0,a)|\leq C|y|$. Taking $r_0$ smaller if necessary gives the desired lower bound for $\widehat \Sigma$. Similarly, $\widehat b(y,a)=s^{-1}\Sigma(z,a_0)^{-1/2}b(z+Ty,a)$ is uniformly bounded and Lipschitz in $y$. Under \eqref{actionLip}, the Lipschitz constants in $a$ of $\widehat\sigma$ and $\widehat b$ are bounded by $Cs$ and $C$, respectively. The desired estimate for $\widehat \Sigma$ follows from the boundedness of $\widehat\sigma$.

{\bf Case 2.} Suppose \eqref{compB} holds. In this case, $\widehat\sigma(y,a)=\sigma(z+sy,a)/s$ and $\widehat b(y,a)=b(z+sy,a)/s$. The bounds on $\widehat \Sigma$ and $\widehat b$ follow readily from \eqref{growth}, \eqref{compB} and $\sqrt{1+|z+sy|^2}\asymp s$. As the factor $s$ in $z+sy$ cancels out with $1/s$, the Lipschitz constants in $y$ are bounded independently of $z$. The same holds for the Lipschitz constants in $a$ by \eqref{actionLip}.

Finally, in both cases, $\widehat r$ is uniformly bounded by \eqref{growth} and $|D_y\widehat r(y,a)|\leq C\|T\|_{\mathrm{op}}s^{p-1}/(\tau^2s^p)\leq C$ a.e.\ by Assumption~\ref{ass:rate}. As $\widehat r$ is locally Lipschitz, this gives the desired Lipschitz estimate on $B_{2r_0}$. The last inequality in \eqref{actionLip} gives the estimate in $a$.
\end{proof}

\subsection{Uniform Estimates Independent of the Initial State}

Note that in Case 1 above, $\widehat\rho=\rho/(1+|z|^2)\to0$ as $|z|\to\infty$. Hence, a direct application of the interior estimate in Lemma~\ref{ellhjb} may give a constant depending on $z$. To overcome this difficulty, we introduce an additional space variable.

\begin{Lemma}\label{uniformjet}
Let $r_0$ be as in Lemma~\ref{scaleddata}. There exist $\alpha\in(0,1)$ and $C>0$ such that
\be\label{jet}
	\sup_{z\in\R^d,\ \lambda\geq 0}\bigg\|\frac{V_\lambda(z+T\,\cdot)}{w_p(z)}\bigg\|_{\Cc^{2,\alpha}(\overline B_{r_0})}\leq C.
\ee
\end{Lemma}

\begin{proof}
Fix any $\lambda\geq 0$. Let $\widehat{\Hc}(y,P,Q)$ be the Hamiltonian in the proof of Lemma~\ref{ellhjb} with coefficients as in \eqref{scaled} and entropy parameter $\lambda/(\tau^2w_p(z))$. By \eqref{hjb} and \eqref{scaledid}, $\widehat\rho\widehat V_\lambda=\widehat{\Hc}(y,D_y\widehat V_\lambda,D_y^2\widehat V_\lambda)$. Moreover, $\sup_{B_{2r_0}}|\widehat V_\lambda|\leq C$ by Theorem~\ref{thm:solv} and \eqref{common}. In view of Lemma~\ref{scaleddata} and the observation following \eqref{gibbsid}, all the bounds in the proof of Lemma~\ref{ellhjb}, except possibly the positive lower bound on $\widehat\rho$, are uniform in $z$ and $\lambda$.

Now take $l:=(1+\rho-\widehat\rho)^{1/2}$ and consider $Z(y,t):=e^{lt}\widehat V_\lambda(y)$ for $(y,t)\in B_{2r_0}\subset\R^{d+1}$. Note that $1\leq l\leq (1+\rho)^{1/2}$. As $Z_{tt}=l^2 Z$, we obtain
\be\label{lift}
	(1+\rho)Z-Z_{tt}
	-e^{lt}\widehat{\Hc}(y,e^{-lt}D_y Z,e^{-lt}D_y^2 Z)=0 .
\ee
For any nonnegative symmetric $(d+1)\times(d+1)$ matrix $N$, increasing the Hessian by $N$ decreases the left hand side of \eqref{lift} by an amount between $c\tr N_{yy}+N_{tt}$ and $C\tr N_{yy}+N_{tt}$, with $N_{yy}$ the leading $d\times d$ block. This gives uniform ellipticity in all $d+1$ variables. The concavity in the Hessian follows from the convexity of $\widehat{\Hc}$ in $Q$. Also, as $\widehat{\Hc}(y,0,0)$ is uniformly bounded and $\widehat{\Hc}$ is uniformly Lipschitz in $(P,Q)$, for $|t|,|t'|\leq 2r_0$,
\begin{align*}
	&\left|e^{lt}\widehat{\Hc}(y,e^{-lt}P,e^{-lt}Q)
	-e^{lt'}\widehat{\Hc}(y,e^{-lt'}P,e^{-lt'}Q)\right|\leq C|t-t'|(1+|P|+|Q|).
\end{align*}

	Similarly, by Lemma~\ref{scaleddata} and the observation following \eqref{gibbsid}, for any $y,y'\in B_{2r_0}\subset\R^d$ and $|t|\leq 2r_0$, we have
\begin{align*}
	&\left|e^{lt}\widehat{\Hc}(y,e^{-lt}P,e^{-lt}Q)
	-e^{lt}\widehat{\Hc}(y',e^{-lt}P,e^{-lt}Q)\right|\\
	&\leq\sup_{a\in U}\bigg\{
	\frac12|\widehat\Sigma(y,a)-\widehat\Sigma(y',a)||Q|
	+|\widehat b(y,a)-\widehat b(y',a)||P|
	+e^{lt}|\widehat r(y,a)-\widehat r(y',a)|\bigg\}\\
	&\leq C|y-y'|(1+|P|+|Q|).
\end{align*}
Combining the above two estimates and recalling that $\widehat{\Hc}$ is uniformly Lipschitz in $P$, we get, for any $(y,t),(y',t')\in B_{2r_0}\subset\R^{d+1}$,
\begin{align*}
	&\left|e^{lt}\widehat{\Hc}(y,e^{-lt}P,e^{-lt}Q)
	-e^{lt'}\widehat{\Hc}(y',e^{-lt'}P',e^{-lt'}Q)\right|\\
	&\leq C\big[|P-P'|+(1+|P|+|P'|+|Q|)(|y-y'|+|t-t'|)\big].
\end{align*}
Moreover, by \eqref{common},
$|e^{lt}\widehat{\Hc}(y,0,0)|\leq e^{2r_0\sqrt{1+\rho}}\sup_{a\in U}|\widehat r(y,a)|\leq C$.

We are now ready to apply \cite[Lemma~3.4]{TZZ}. To this end, as in the proof of Lemma~\ref{ellhjb}, we first extend the operator in \eqref{lift} to the entire $\R^{d+1}$ in its spatial argument $(y,t)$ by replacing $(y,t)$ therein by its nearest point projection onto $\overline B_{2r_0}\subset\R^{d+1}$. As this projection is $1$-Lipschitz and coincides with the identity on $\overline B_{2r_0}$, the above estimates hold on $\R^{d+1}$ with the same constants, while \eqref{lift} remains unchanged on $B_{2r_0}$. This gives condition (a) in \cite[Section~3.1]{TZZ}. Condition (b) follows from the uniform ellipticity established above, while condition (c) holds with $1+\rho$ in place of $\rho$ therein. In particular, all the constants in (a)--(c) are independent of $z$ and $\lambda$.

On the other hand, by Theorem~\ref{thm:solv} and \eqref{common},
\begin{align*}
	\sup_{(y,t)\in B_{2r_0}}|Z(y,t)|
	\leq e^{2r_0\sqrt{1+\rho}}
	\sup_{y\in B_{2r_0}}\frac{|V_\lambda(z+Ty)|}{w_p(z)}
	\leq Me^{2r_0\sqrt{1+\rho}}
	\sup_{y\in B_{2r_0}}\frac{w_p(z+Ty)}{w_p(z)}\leq C.
\end{align*}
Hence, by applying \cite[Lemma~3.4]{TZZ} to the equation for $-Z$ as in the proof of Lemma~\ref{ellhjb} (with $R_1=3r_0/2$ and $R_2=2r_0$ therein), we have that $\|Z\|_{\Cc^{2,\alpha}(\overline B_{r_0})}\leq C$ for some $\alpha\in(0,1)$ and $C>0$ independent of $z$ and $\lambda$. Then by $Z(y,0)=\widehat V_\lambda(y)$, we have
$$
\bigg\|\frac{V_\lambda(z+T\,\cdot)}{w_p(z)}\bigg\|_{\Cc^{2,\alpha}(\overline B_{r_0})}
=\|\widehat V_\lambda\|_{\Cc^{2,\alpha}(\overline B_{r_0})}
\leq\|Z\|_{\Cc^{2,\alpha}(\overline B_{r_0})}\leq C,
$$
which yields \eqref{jet}.

\end{proof}

With the help of Lemma~\ref{uniformjet}, we now improve the estimate in \eqref{hest} to the following.

\begin{Lemma}\label{uniformsource}
There exist $\theta\in(0,1/2)$ and $C>0$ such that, for all $z\in\R^d$ and $k\in\N$,
\be\label{scaledh}
	\begin{aligned}
		&\big\|\min\big\{\widehat{\Hc}_{\widehat\lambda_{k+1}}[\widehat v^k]-\widehat\rho\widehat v^k,\,
		(\widehat\rho-\widehat\Lc^{\pih^k})(\widehat V_\lambda-\widehat v^k)\big\}\big\|_{L^d(B_{r_0})}\leq C\bigg(\frac{v^{k+1}(z)-v^k(z)}{w_p(z)}\bigg)^\theta.
	\end{aligned}
\ee
For Gibbs PI, given $\bar\lambda>0$, the same constants can be used for all the above sequences with $\lambda_1\leq \bar\lambda$.
\end{Lemma}

\begin{proof}
By Lemma~\ref{scaleddata} and $0<\widehat\rho\leq \rho$, the coefficients in \eqref{eq:R} and \eqref{eq:g} after the change of variables satisfy the bounds in Lemma~\ref{linear} uniformly in $z$. Hence, applying \eqref{respower} and \eqref{derpower} of Lemma~\ref{switch} in the new variables with $D=B_{r_0}$ gives, for some $\gamma\in(0,1)$ independent of $z$ and $k$,
\bee
	\begin{aligned}
		&\int_D\big(\widehat{\Hc}_{\widehat\lambda_{k+1}}[\widehat v^k]-\widehat\rho\widehat v^k\big)^\gamma dy
		\leq C\bigg(\frac{v^{k+1}(z)-v^k(z)}{w_p(z)}\bigg)^\gamma,\\
		&\int_D\big((\widehat\rho-\widehat\Lc^{\pih^k})(\widehat V_\lambda-\widehat v^k)
		+|D_y(\widehat V_\lambda-\widehat v^k)|+|D_y^2(\widehat V_\lambda-\widehat v^k)|\big)^\gamma dy\leq C\bigg(\frac{V_\lambda(z)-v^k(z)}{w_p(z)}\bigg)^\gamma\leq C.
	\end{aligned}
\eee
This, along with \eqref{jet}, yields $\sup_{j\in\N}\int_D(|D_y\widehat v^j|+|D_y^2\widehat v^j|)^\gamma dy\leq C$.

By \eqref{eval}, \eqref{common} and \eqref{jet}, on $D$ we have
$$
	0\leq(\widehat\rho-\widehat\Lc^{\pih^k})(\widehat V_\lambda-\widehat v^k)
	\leq\begin{cases}
		C,&\hbox{a.e.\ for standard PI},\\
		C+\widehat\lambda_k D_{KL}(\pih^k\|\nu),&\hbox{for Gibbs PI}.
	\end{cases}
$$
For $U$ finite, the latter is bounded uniformly in $z$ and $k$. Under Assumption~\ref{ass:entropy} (ii), the difficulty is that the Lipschitz constant of $a\mapsto\widehat H[\widehat v^{k-1}](y,a)$, $k\geq 2$, can grow with $s$. Indeed, by Lemma~\ref{scaleddata}, it is bounded by $C(1+s)(1+|D_y\widehat v^{k-1}|+|D_y^2\widehat v^{k-1}|)$. The key observation is that, as $\tau\geq 1$ and $p>0$,
$$
	\omega(\widehat\lambda_k)\leq C_{\bar\lambda},\qquad
	\widehat\lambda_k\ln(1+s)
	\leq \bar\lambda s^{-p}\ln(1+s)\leq C_{\bar\lambda,p}.
$$
Hence, Lemma~\ref{soft} with $t=\widehat\lambda_k$ gives
$$
	\widehat\lambda_k D_{KL}(\pih^k\|\nu)\leq C+C\ln\big(1+|D_y\widehat v^{k-1}|+|D_y^2\widehat v^{k-1}|\big).
$$
Recalling $\pih^1=\nu$ and arguing as in the proof of Lemma~\ref{moments}, we obtain \eqref{gmom} for $(\widehat\rho-\widehat\Lc^{\pih^k})(\widehat V_\lambda-\widehat v^k)$ uniformly in $z$. Applying H\"older's inequality to the minimum in \eqref{scaledh} as in that proof yields \eqref{scaledh} with $\theta=\eps/d$ for any fixed $0<\eps<\min\{\gamma,d/2\}$. Note that, the choice of $\theta$ is independent of $\eta$.
\end{proof}

\subsection{Proof of Theorem~\ref{thm:rates}}

For part (i) of Theorem~\ref{thm:rates}, fix $\eta\in(0,\eta_0]$ and take $(T,\tau)$ as in the first line of \eqref{coordinates}. For part (ii), take $\eta=0$ and $(T,\tau)$ as in the second line of \eqref{coordinates}. In either case, let $E_k:=\|V_\lambda-v^k\|_{p+\eta}$. Recall from \eqref{bias} that $B_k=0$ for both $\lambda_k\equiv\lambda>0$ and $\lambda_k\equiv0$. With a view to Section~\ref{anneal}, we allow for $0<\lambda_k \searrow 0$ as well, in which case $E_k=\|V_0-v^k\|_{p+\eta}$. Suppose that $b_k\geq 0$ satisfies
\be\label{Bscaled}
\sup_{y\in B_{r_0}}\frac{B_k(z+Ty)}{w_{p+\eta}(z)}\leq b_k
\qquad\text{for all }z\in\R^d.
\ee
We take $b_k=0$ in the proof of Theorem~\ref{thm:rates} and specify $b_k$ for $0<\lambda_k \searrow 0$ in Section~\ref{anneal}.

\begin{Lemma}\label{step}
Let $\theta$ be as in Lemma~\ref{uniformsource}. There exist $c\in(0,1)$ and $C>0$ such that, for any $z\in\R^d$ and $k\in\N$,
\be\label{onestep}
	\frac{V_\lambda(z)-v^k(z)}{w_{p+\eta}(z)}
	\leq \bigg(1-\frac{c}{\tau^2}\bigg)E_k+C s^{-\eta(1-\theta)}
	\bigg(\frac{v^{k+1}(z)-v^k(z)}{w_{p+\eta}(z)}\bigg)^\theta+\frac{C b_k}{\tau^2}.
\ee
\end{Lemma}

\begin{proof}
Let $\widehat\Lc$ be the operator associated with the coefficients in \eqref{scaled} and the policy $y\mapsto\pit^k(z+Ty)$ in \eqref{eq:switch}. For $y\in\overline B_{r_0}$, consider
$$
	\psi(y)=\frac{E_k}{w_p(z)}
	\left(w_{p+\eta}(z+Ty)-\frac{a_*}{\tau^2}w_{p+\eta}(z)(r_0^2-|y|^2)\right),
$$
where $a_*>0$ is to be determined. By the definition of $E_k$, $\widehat V_\lambda-\widehat v^k\leq \psi$ on $\partial B_{r_0}$. Moreover, by \eqref{weight} and Lemma~\ref{scaleddata},
\begin{align*}
	(\widehat\rho-\widehat\Lc)w_{p+\eta}(z+Ty)
	&=\tau^{-2}\big((\rho-\Lc^{\pit^k})w_{p+\eta}\big)(z+Ty)\\
	&\geq (\rho-\rho_{p+\eta_0})\tau^{-2} w_{p+\eta}(z+Ty)\geq c_0\tau^{-2} w_{p+\eta}(z).
\end{align*}
As $|(\widehat\rho-\widehat\Lc)(r_0^2-|y|^2)|\leq C_0$ for some $C_0>0$ independent of $z,k$, we may take $a_*>0$ small enough such that $a_*C_0\leq c_0/2$ and $c:=a_*r_0^2<1$. It follows that $(\widehat\rho-\widehat\Lc)\psi\geq 0$. This, along with \eqref{eq:switch}, yields
\begin{align*}
	&(\widehat\rho-\widehat\Lc)(\widehat V_\lambda-\widehat v^k-\psi)(y)\leq\min\big\{\widehat{\Hc}_{\widehat\lambda_{k+1}}[\widehat v^k](y)-\widehat\rho\widehat v^k(y),\,
	(\widehat\rho-\widehat\Lc^{\pih^k})(\widehat V_\lambda-\widehat v^k)(y)\big\}
	+\frac{B_k(z+Ty)}{\tau^2w_p(z)}.
\end{align*}
Applying \eqref{abp} and evaluating at $y=0$, we obtain from \eqref{scaledh} and \eqref{Bscaled} that
$$
	\frac{V_\lambda(z)-v^k(z)}{w_p(z)}
	\leq E_k\frac{w_{p+\eta}(z)}{w_p(z)}\bigg(1-\frac c{\tau^2}\bigg)
	+C\bigg(\frac{v^{k+1}(z)-v^k(z)}{w_p(z)}\bigg)^\theta+\frac{Cb_k w_{p+\eta}(z)}{\tau^2w_p(z)}.
$$
Multiplying both sides by $w_p(z)/w_{p+\eta}(z)=s^{-\eta}$ gives \eqref{onestep}.
\end{proof}

\begin{Lemma}\label{recurrence}
There exist $C_1,c_1>0$ such that, for each $k\in\N$ with $E_k\geq C_1 b_k$,
\be\label{decrease}
	E_{k+1}\leq E_k-c_1 E_k^{1+1/\alpha},\qquad
	\alpha=
	\begin{cases}
		\eta\theta/2,&\text{for }0<\eta\leq\eta_0\text{ under \eqref{compA}},\\
		\theta/(1-\theta),&\text{for }\eta=0\text{ under \eqref{compB}} .
	\end{cases}
\ee
\end{Lemma}

\begin{proof}
As $\{E_k\}_{k\in\N}$ is nonincreasing, we may assume $E_k>0$. Take $C_1\geq 2C/c$, with $C,c$ as in \eqref{onestep}. Then $Cb_k/\tau^2\leq cE_k/(2\tau^2)$. Hence, in what follows, we can drop the last term in \eqref{onestep} upon replacing $c$ by $c/2$, still denoted by $c$. Recall also that $E_k\leq 2M$.

{\bf Case 1.} Suppose \eqref{compB} holds and $\eta=0$. In this case, $\tau=1$. For any $z\in\R^d$ with $(V_\lambda(z)-v^k(z))/w_p(z)\geq (1-c/2)E_k$, \eqref{onestep} implies
$$
	\frac{v^{k+1}(z)-v^k(z)}{w_p(z)}\geq \bigg(\frac{cE_k}{2C}\bigg)^{1/\theta},
	\qquad\frac{V_\lambda(z)-v^{k+1}(z)}{w_p(z)}\leq E_k-\bigg(\frac{cE_k}{2C}\bigg)^{1/\theta}.
$$
For all other $z$, we readily have $(V_\lambda(z)-v^{k+1}(z))/w_p(z)\leq (1-c/2)E_k$ by monotonicity. As $E_k\leq 2M$, taking the supremum over $z$ gives $E_{k+1}\leq E_k-c_1 E_k^{1/\theta}$ for some $c_1>0$, as desired. Note that the supremum need not be attained in this case.

{\bf Case 2.} Suppose \eqref{compA} holds and $0<\eta\leq \eta_0$. If $E_{k+1}<E_k/2$, \eqref{decrease} follows by taking $c_1$ sufficiently small. Suppose now that $E_{k+1}\geq E_k/2$. As $(V_\lambda(x)-v^{k+1}(x))/w_{p+\eta}(x)\leq 2M(1+|x|^2)^{-\eta/2}\to0$ as $|x|\to\infty$, there exists $z\in\R^d$ at which this quotient attains $E_{k+1}$. For this particular $z$, we have
\be\label{location}
	E_k\leq 2E_{k+1}\leq 4Ms^{-\eta},\qquad
	\frac{v^{k+1}(z)-v^k(z)}{w_{p+\eta}(z)}=\frac{V_\lambda(z)-v^k(z)}{w_{p+\eta}(z)}-E_{k+1}\leq E_k-E_{k+1}.
\ee
In view of \eqref{location}, applying \eqref{onestep} at this same $z$ with $\tau=s$ gives
\bee
	\begin{aligned}
		cs^{-2}E_k&\leq E_k-E_{k+1}+Cs^{-\eta(1-\theta)}(E_k-E_{k+1})^\theta\leq C's^{-\eta(1-\theta)}(E_k-E_{k+1})^\theta,
	\end{aligned}
\eee
where we used $(E_k-E_{k+1})^{1-\theta}\leq (4Ms^{-\eta})^{1-\theta}$. As $2-\eta(1-\theta)>0$ and $s\leq (4M/E_k)^{1/\eta}$ by \eqref{location}, it follows that
$$
	(E_k-E_{k+1})^\theta\geq c's^{-2+\eta(1-\theta)}E_k
	\geq c''E_k^{1+(2-\eta(1-\theta))/\eta}=c''E_k^{\theta+2/\eta}.
$$
Raising both sides to the power $1/\theta$ yields \eqref{decrease}.
\end{proof}

\begin{proof}[{\bf Proof of Theorem~\ref{thm:rates}}]
As $b_k=0$ for all $k\in\N$, we may apply Lemma~\ref{recurrence} at each iteration. If $E_k=0$ for some $k$, then $E_j=0$ for all $j\geq k$. Otherwise, by the convexity of $x\mapsto x^{-1/\alpha}$ on $(0,\infty)$ and \eqref{decrease},
\be\label{recursum}
	E_{k+1}^{-1/\alpha}-E_k^{-1/\alpha}
	\geq \frac{E_k-E_{k+1}}{\alpha E_k^{1+1/\alpha}}
	\geq \frac{c_1}{\alpha}.
\ee
By summing up the above inequalities, we get $E_k\leq [E_1^{-1/\alpha}+c_1(k-1)/\alpha]^{-\alpha}$ whenever $E_k>0$. The desired results now follow from $E_1\leq 2M$. For Gibbs PI, the uniformity in $\lambda\in(0,\bar\lambda]$ follows from Lemmas~\ref{uniformjet}--\ref{recurrence}.
\end{proof}


\section{Policy Iteration with Vanishing Entropy Regularization}\label{anneal}

In this section, we take $0<\lambda_k \searrow 0$ in Gibbs PI and intend to show that $v^k$ converges to $V_0$ in \eqref{eq:value}. Recall from \eqref{residualKL} that the change of the entropy parameter from $\lambda_k$ to $\lambda_{k+1}$ gives rise to an additional {\it nonnegative} term in $\Hc_{\lambda_{k+1}}[v^k]-\rho v^k$. Hence, the monotonicity of $\{v^k\}_{k\in\N}$ is retained. To estimate $V_0-v^k$ by use of \eqref{eq:switch}, it remains to bound $B_k=\Hc_0[V_0]-\Hc_{\lambda_{k+1}}[V_0]$.

\begin{Lemma}\label{biasestimate}
Let Assumptions~\ref{ass:data} and \ref{ass:entropy} hold. For any $R>0$, there exists $C_R>0$ such that
\be\label{biaslocal}
	0\leq B_k(x)=\Hc_0[V_0](x)-\Hc_{\lambda_{k+1}}[V_0](x)\leq C_R\omega(\lambda_{k+1}),\quad\forall x\in B_R,\ k\in\N.
\ee
If, in addition, Assumption~\ref{ass:rate} and either \eqref{compA} or \eqref{compB} hold, then \eqref{Bscaled} holds with $b_k=C\omega(\lambda_{k+1})$. If $U$ is finite, we may replace $\omega(t)$ by $t$ in both estimates.
\end{Lemma}

\begin{proof}
	Fix $t>0$. If $U$ is finite, applying Lemma~\ref{soft} with $f=H[V_0](x,\cdot)$ gives $0\leq\Hc_0[V_0](x)-\Hc_t[V_0](x)\leq t\ln(1/\nu_{\min})$ for all $x\in\R^d$. By taking $t=\lambda_{k+1}$ and recalling that $w_{p+\eta}\geq 1$, we obtain both \eqref{biaslocal} and \eqref{Bscaled} with $\omega(t)$ replaced by $t$.

	Under Assumption~\ref{ass:entropy} (ii), for any $x\in B_R$ and $a,a'\in U$, we have
	$$
		|H[V_0](x,a)-H[V_0](x,a')|
		\leq C_R\big(1+|D_xV_0(x)|+|D_x^2V_0(x)|\big)|a-a'|\leq C_R|a-a'|,
	$$
	where the last inequality follows from Theorem~\ref{thm:solv} (i).
	Applying \eqref{log} with $f=H[V_0](x,\cdot)$ and $t=\lambda_{k+1}$ then yields \eqref{biaslocal}.
For \eqref{Bscaled}, fix an arbitrary $z\in\R^d$ and take $(T,\tau)$ as in \eqref{coordinates}. Recall that $s=\sqrt{1+|z|^2}$ and set $\widehat t=t/(\tau^2s^p)$. By \eqref{scaledid}, for any $y\in B_{r_0}$,
	$$
		\frac{\Hc_0[V_0](z+Ty)-\Hc_t[V_0](z+Ty)}{\tau^2w_p(z)}
		=\widehat{\Hc}_0[\widehat V_0](y)-\widehat{\Hc}_{\widehat t}[\widehat V_0](y).
	$$
	By Lemmas~\ref{scaleddata} and \ref{uniformjet}, the same calculation as above gives
	$$
		|\widehat H[\widehat V_0](y,a)-\widehat H[\widehat V_0](y,a')|
		\leq C(1+s)|a-a'|,\qquad a,a'\in U.
	$$
	Then by applying \eqref{log} with $f=\widehat H[\widehat V_0](y,\cdot)$ and $\widehat t$ in place of $t$ therein, we get
	\begin{align*}
		\frac{\Hc_0[V_0](z+Ty)-\Hc_t[V_0](z+Ty)}{w_p(z)}
		&\leq C\tau^2\widehat t\big(1+{\color{black}[(\ln(1/\widehat t))\vee0]}+\ln(1+s)\big)\\
		&\leq \frac{Ct}{s^p}\big(1+{\color{black}[(\ln(1/t))\vee0]}+(p+3)\ln(1+s)\big)
		\leq C'\omega(t),
	\end{align*}
	where we used $\tau^2\widehat t=t/s^p$, ${\color{black}(\ln(1/\widehat t))\vee0}\leq{\color{black}[(\ln(1/t))\vee0]}+(p+2)\ln s$ as $1\leq\tau\leq s$, and $\sup_{s\geq 1}s^{-p}\ln(1+s)<\infty$ as $p>0$. Note that $w_{p+\eta}(z)\geq w_p(z)$, then taking $t=\lambda_{k+1}$ gives \eqref{Bscaled} with $b_k=C'\omega(\lambda_{k+1})$.
\end{proof}

As a byproduct, we obtain the following estimate of the difference between the two optimal value functions. 

\begin{Corollary}\label{valuedifference}
Let Assumptions~\ref{ass:data} and \ref{ass:entropy} hold. Suppose that either $U$ is finite or both Assumption~\ref{ass:rate} and \eqref{compA} hold. Then, for some $C>0$,
\bee
	0\leq V_0(x)-V_\lambda(x)\leq C\omega(\lambda)(1+|x|^2)^{p/2},\quad\forall x\in\R^d,\ \lambda>0.
\eee
For $U$ finite, the upper bound can be replaced by $\lambda\ln(1/\nu_{\min})/\rho$.
\end{Corollary}

\begin{proof}
	The first inequality follows from Lemma~\ref{verification} and the nonnegativity of the entropy cost. Let $\pi=\Gamma_\lambda[V_0]$. By \eqref{e1}, we have that
\[
    \Hc_\lambda[V_0]-\Hc_\lambda[V_\lambda]
    \leq \Lc^\pi(V_0-V_\lambda).
\]
Now by \eqref{hjb},
	\begin{align*}
		(\rho-\Lc^\pi)(V_0-V_\lambda)
		&=\Hc_0[V_0]-\Hc_\lambda[V_\lambda]-\Lc^\pi(V_0-V_\lambda)
		\leq\Hc_0[V_0]-\Hc_\lambda[V_0].
	\end{align*}
	Under Assumption~\ref{ass:rate} and \eqref{compA}, by taking $z=x$, $y=0$ and $t=\lambda$ in the proof of Lemma~\ref{biasestimate}, we see that the right-hand side in the above inequality is bounded by $C\omega(\lambda)w_p(x)$. It then follows from \eqref{weight} with $q=p$ that
	$$
		(\rho-\Lc^\pi)\bigg(V_0-V_\lambda-\frac{C\omega(\lambda)}{\rho-\rho_p}w_p\bigg)\leq 0.
	$$
	As $\|V_0\|_p+\|V_\lambda\|_p\leq 2M$ by Theorem~\ref{thm:solv}, applying \eqref{comparison} yields the desired estimate. For $U$ being finite, $\Hc_0[V_0]-\Hc_\lambda[V_0]\leq\lambda\ln(1/\nu_{\min})$ by Lemma~\ref{soft}. Thus, applying \eqref{comparison} to $V_0-V_\lambda-\lambda\ln(1/\nu_{\min})/\rho$ gives the asserted bound.
\end{proof}


\begin{proof}[{\bf Proof of Theorem~\ref{vanishing}}]
{\bf Part (i).} By Lemma~\ref{gibbsexistence}, $v^k\leq v^{k+1}$ for all $k\in\N$. Moreover, by Lemma~\ref{verification} and the representation of $v^k$ in Theorem~\ref{thm:solv} (ii),
\be\label{unpenalized}
	\begin{cases}
		0\leq V_0(x)-V^{\pi^k}_0(x)\leq V_0(x)-v^k(x),\\
		V^{\pi^k}_0(x)-v^k(x)=\lambda_k\E_x\bigg[\int_0^\infty e^{-\rho t} D_{KL}(\pi^k(X_t)\|\nu)dt\bigg],
	\end{cases}
\ee
Fix $R\geq 1$ and $0<\eta\leq\eta_0$. By \eqref{biaslocal}, as $\lambda_k\searrow 0$ and $\omega$ is nondecreasing,
	$$
		\sup_{j\geq\lfloor k/2\rfloor}\|B_j\|_{L^\infty(B_R)}
		\leq C_R\sup_{j\geq\lfloor k/2\rfloor}\omega(\lambda_{j+1})
		=C_R\omega(\lambda_{\lfloor k/2\rfloor+1})\to 0.
	$$
	Hence, by \eqref{ballest} with $\lambda=\lim_{j\to\infty}\lambda_j=0$, we have $\limsup_{k\to\infty}\|V_0-v^k\|_{p+\eta}\leq C(1+R^2)^{-\eta/2}$, where $C$ is independent of $R$. Letting $R\to\infty$ yields \eqref{annealconv} for $0<\eta\leq\eta_0$. For $\eta>\eta_0$, we simply use $\|V_0-v^k\|_{p+\eta}\leq\|V_0-v^k\|_{p+\eta_0}$.

	Now fix any $R>0$. Applying \eqref{derpower} with $D=B_R(0)$ and $\lambda=0$ gives \eqref{mainjets} with $V_0$ in place of $V_\lambda$ and
	$$
		\int_{B_R}\big((\rho-\Lc^{\pi^k})(V_0-v^k)(x)\big)^{\gamma_R}dx
		\leq C_R\big(V_0(0)-v^k(0)\big)^{\gamma_R}\to 0,
	$$
	where the convergence follows from \eqref{annealconv}. Thus, given any subsequence of $\{\pi^k\}_{k\in\N}$, along a further subsequence (without relabeling) we have $(\rho-\Lc^{\pi^k})(V_0-v^k)(x)\to 0$ for a.e.\ $x\in B_R$. Fix such an $x$. By \eqref{gapordinary} and the nonnegativity of $D_{KL}(\pi^k(x)\|\nu)$,
	$$
		0\leq\int_U\big(\Hc_0[V_0](x)-H[V_0](x,a)\big)\pi^k(x,da)
		\leq(\rho-\Lc^{\pi^k})(V_0-v^k)(x)\to 0.
	$$
	As $U$ is compact, $\Pc(U)$ is weakly compact. For any weak limit point $\varpi$ of $\{\pi^k(x)\}_{k\in\N}$, the continuity of $H[V_0](x,\cdot)$ gives
	$\int_U(\Hc_0[V_0](x)-H[V_0](x,a))\varpi(da)=0$. As the integrand is nonnegative, $\varpi$ is supported on the set of maximizers of $H[V_0](x,\cdot)$. Whenever the maximizer is unique, all weak limit points coincide with the Dirac measure at this maximizer. Hence, under the uniqueness assumption, along the further subsequence we have the desired weak convergence for a.e.\ $x\in B_R$. As the initial subsequence and $R>0$ are arbitrary, this gives the asserted convergence locally in measure.

	{\bf Part (ii).} Under \eqref{compA}, fix $\eta\in(0,\eta_0]$ and take $\alpha=\eta\theta/2$. Under \eqref{compB}, take $\eta=0$ and $\alpha=\theta/(1-\theta)$. In either case, recall that $E_j=\|V_0-v^j\|_{p+\eta}$. By Lemma~\ref{biasestimate}, we may take $b_j=C\omega(\lambda_{j+1})$ in \eqref{Bscaled}. Then by taking $\bar\lambda=\lambda_1$ in Lemma~\ref{uniformsource} and $C_2:=C_1C$ with $C_1$ as in Lemma~\ref{recurrence}, we obtain from \eqref{decrease} that, for any $j\in\N$,
	$$
		E_j\geq C_2\omega(\lambda_{j+1})\Longrightarrow
		E_{j+1}\leq E_j-c_1E_j^{1+1/\alpha}.
	$$
	Fix $k\geq 2$ and take $m=\lfloor k/2\rfloor$. By \eqref{annealconv} and the monotonicity of $\omega$, both $\{E_j\}_{j\in\N}$ and $\{\omega(\lambda_{j+1})\}_{j\in\N}$ are nonincreasing. If $E_j<C_2\omega(\lambda_{j+1})$ for some $m\leq j<k$, then
	$
	E_k\leq E_j<C_2\omega(\lambda_{j+1})\leq C_2\omega(\lambda_{m+1}).
	$

	Suppose now that $E_j\geq C_2\omega(\lambda_{j+1})$ for all $m\leq j<k$. We may assume $E_k>0$, in which case $E_j\geq E_k>0$ for all $m\leq j<k$. As in \eqref{recursum}, by the convexity of $x\mapsto x^{-1/\alpha}$ on $(0,\infty)$ and the above estimate for $E_{j+1}$,
	\begin{align*}
		E_k^{-1/\alpha}-E_m^{-1/\alpha}
		&=\sum_{j=m}^{k-1}\big(E_{j+1}^{-1/\alpha}-E_j^{-1/\alpha}\big)
		\geq\sum_{j=m}^{k-1}\frac{E_j-E_{j+1}}{\alpha E_j^{1+1/\alpha}}
		\geq\frac{c_1(k-m)}{\alpha}.
	\end{align*}
	Since $k-m\geq k/2$, we get $E_k\leq(2\alpha/(c_1 k))^\alpha$. Combining the two cases, we have that
	$$
		E_k\leq\bigg(\frac{2\alpha}{c_1}\bigg)^\alpha k^{-\alpha}
		+C_2\omega(\lambda_{\lfloor k/2\rfloor+1}),
	$$
	which gives \eqref{annealrate}. For $U$ being finite, the same argument applies with $b_j=C\lambda_{j+1}$ by Lemma~\ref{biasestimate}. The estimates for $V_0^{\pi^k}$ follow readily from \eqref{unpenalized}.

	Finally, for $\lambda_j=1/j$, as $k/2\leq m+1\leq k$ and $\alpha<1$ in either case, we have $\omega(\lambda_{m+1})\leq 2(1+\ln k)/k\leq C_\alpha k^{-\alpha}$, which completes the proof.
\end{proof}

\begin{Remark}
For instance, by taking $\lambda_k=k^{-a}$ for some $a>0$, we obtain from \eqref{annealrate} that
$$
	\begin{aligned}
		&\|V_0-v^k\|_{p+\eta}\leq C_\eta\big(k^{-\eta\theta/2}+k^{-a}(1+\ln k)\big)
		&&\hbox{under \eqref{compA}},\quad 0<\eta\leq\eta_0,\\
		&\|V_0-v^k\|_p\leq C\big(k^{-\theta/(1-\theta)}+k^{-a}(1+\ln k)\big)
		&&\hbox{under \eqref{compB}}.
	\end{aligned}
$$
For $U$ being finite, $1+\ln k$ can be omitted in both estimates. 
\end{Remark}
\ \\
\textbf{Acknowledgements}: Zhenhua Wang is supported by Shandong Excellent Young Scientists Fund Program (Overseas) under grant No. 2025HWYQ–022 and National Natural Science Foundation of China (NSFC) under grant No.12501659.

\end{document}